\documentclass[12pt,reqno]{amsart}
\usepackage[a4paper,margin=29mm]{geometry}
\usepackage[T1]{fontenc}
\usepackage{lmodern}
\usepackage{amsmath,amssymb,amsthm,mathtools,mathrsfs}
\usepackage{microtype}
\usepackage{needspace}
\usepackage{array}
\usepackage[all]{xy}
\usepackage[x11names]{xcolor}
\usepackage{tikz}
\usetikzlibrary{arrows.meta}

\tikzset{
  proof diagram/.style={
    x=.34\linewidth,
    y=1.72cm,
    every node/.style={
      draw=black!65,
      rounded corners=2pt,
      align=center,
      font=\footnotesize,
      minimum width=.29\linewidth,
      minimum height=10.5mm,
      inner xsep=3pt,
      inner ysep=2pt
    }
  },
  proof arrow/.style={
    -{Stealth[length=2mm]},
    semithick,
    draw=black!75
  }
}
\usepackage[colorlinks=true,linkcolor=DodgerBlue3,citecolor=Tomato3,urlcolor=Purple4]{hyperref}
\hypersetup{pdftitle={Boundary geometry and projection norms},pdfsubject={A logarithmic Kodaira--Spencer criterion and Weil--Petersson totally geodesic loci},pdfkeywords={moduli of curves, Teichmuller metric, Weil--Petersson metric, logarithmic Kodaira--Spencer map},bookmarksnumbered=true}
\renewcommand{\eqref}[1]{\hyperref[#1]{(\ref*{#1})}}
\numberwithin{equation}{section}
\newtheorem{theorem}{Theorem}[section]

\newtheorem*{questionno}{Question} 
\newtheorem{bigthm}{Theorem}

\newcounter{stepseries}
\newtheorem{step}{Step}[stepseries]

\newtheorem{lemma}[theorem]{Lemma}
\newtheorem{proposition}[theorem]{Proposition}
\newtheorem{corollary}[theorem]{Corollary}
\theoremstyle{definition}
\newtheorem{definition}[theorem]{Definition}
\newtheorem{remark}[theorem]{Remark}
\allowdisplaybreaks[1]
\newcommand{\doi}[1]{\href{https://doi.org/#1}{\nolinkurl{doi:#1}}}
\newcommand{\arxiv}[1]{\href{https://arxiv.org/abs/#1}{\nolinkurl{arXiv:#1}}}
\newcommand{\C}{\mathbb C}

\newcommand{\Z}{\mathbb Z}

\newcommand{\im}{\operatorname{im}}

\newcommand{\KS}{\kappa}
\newcommand{\A}{\mathcal A}
\newcommand{\M}{\mathcal M}
\newcommand{\Qbd}{Q_{\mathrm{bd}}}
\newcommand{\Abd}{\mathcal A_{\mathrm{bd}}}
\newcommand{\Pbd}{P_{\mathrm{bd}}}
\newcommand{\Pnodlim}{P_{\mathrm{nod}}^{\mathrm{lim}}}
\newcommand{\Pnod}{P_{\mathrm{nod}}}
\newcommand{\Pbdnod}{P_{\mathrm{bd}\leftarrow\mathrm{nod}}}
\newcommand{\Pnodbd}{P_{\mathrm{nod}\leftarrow\mathrm{bd}}}
\DeclareMathOperator{\ord}{ord}

\theoremstyle{plain} 
\newtheorem{bigcor}{Corollary}

\newcommand{\runningtitlesize}{7.5} 
\DeclareRobustCommand{\runningtitlefont}{\fontsize{\runningtitlesize}{9}\selectfont}
\title[\runningtitlefont Characterization of Teichm\"uller TG and finiteness of WP TG in $\mathcal M_{g,n}$]{A characterization of Teichm\"uller totally geodesic subvarieties and finiteness of Weil--Petersson totally geodesic subvarieties in $\mathcal M_{g,n}$}

\author[T. Hu]{Tianzhi Hu}
\address{School of Mathematics and Statistics,
Wuhan University, Wuhan, Hubei 430072, P.R. China}
\email{hutianzhi@whu.edu.cn}

\author[Y. Li]{Yi Li}
\address{Shanghai Institute for Mathematics and
Interdisciplinary Sciences (SIMIS), Shanghai, P.R. China}
\email{yilicms@simis.cn}

	\author[R. Zhang]{Runze Zhang}
	\address{The Institute of Mathematical Sciences and Department of Mathematics, The Chinese University of
		Hong Kong, Shatin, N.T., Hong Kong}
	\email{runze.zhang@unice.fr, runzezhang@cuhk.edu.hk}
\urladdr{\href{https://sites.google.com/view/runzezhang}
{https://sites.google.com/view/runzezhang}} 

\author[K. Zuo]{Kang Zuo}
\address{School of Mathematics and Statistics,
Wuhan University, Wuhan, Hubei 430072, P.R. China; Shanghai Institute for Mathematics and
Interdisciplinary Sciences (SIMIS), Shanghai, P.R. China; Institut f\"ur Mathematik,
Johannes Gutenberg-Universit\"at Mainz, 55099 Mainz, Germany}
\email{zuok@uni-mainz.de}
\date{}


\begin{document}
	\begin{abstract}
		For every pair $(g,n)$ with $2g-2+n>0$, we characterize Teichm\"uller totally geodesic algebraic subvarieties of $\M_{g,n}$ by the existence of a holomorphic splitting of the logarithmic cotangent Kodaira--Spencer map after passing to a finite cover.
		We further prove that every closed Weil--Petersson totally geodesic subvariety is Teichm\"uller totally geodesic.
		Wright's finiteness theorem for Teichm\"uller totally geodesic subvarieties of complex dimension at least two \cite{Wright} therefore implies finiteness of closed algebraic Weil--Petersson totally geodesic subvarieties of $\dim\ge2$.
		Combining this with Hu--Zuo's finiteness theorem for Weil--Petersson totally geodesic curves \cite{HZ}, we conclude that $\M_{g,n}$ contains only finitely many closed Weil--Petersson totally geodesic subvarieties. We further show that, except possibly in complex dimension two,
every such submanifold arises from a covering construction.
	\end{abstract}
	\maketitle
	
	\section{Introduction}
	\subsection{Background}
	For $2g-2+n>0$, the moduli space $\M_{g,n}$ of smooth
curves of genus $g$ with $n$ ordered marked points carries
two natural metrics.
The Teichm\"uller metric is a complete Finsler metric and
coincides with the Kobayashi metric \cite{Royden,EK},
while the Weil--Petersson (WP) metric is a K\"ahler metric
which is incomplete whenever $(g,n)\ne(0,3)$
\cite{MasurWP}.

	One-dimensional totally geodesic subvarieties of
	$\M_{g,n}$ with respect to the Teichm\"uller metric are
	called \textit{Teichm\"uller curves}.
	McMullen proved that every Teichm\"uller curve in $\M_g$
	is rigid \cite{McMRig}.
	Nevertheless, even $\M_2$ could contain infinitely many such
	curves \cite{HL}.
	Finiteness results for algebraically primitive
	Teichm\"uller curves were obtained in certain cases by
	M\"oller \cite{MoFin} and Bainbridge--Habegger--M\"oller
	\cite{BHM}.
	Later, Eskin--Filip--Wright  proved that there are only finitely many Teichm\"uller curves
	whose trace fields have degree greater than two in each
	genus
	\cite[Corollary 1.6]{EFW}.
	
	In higher dimensions, no such arithmetic assumption is
	needed.
	Wright proved that $\M_{g,n}$ contains only finitely many
	Teichm\"uller totally geodesic subvarieties of complex
	dimension at least two \cite[Theorem 1.2]{Wright}.

    \medskip
	For the Weil--Petersson metric, Serv\'an established the
local rigidity of positive-dimensional totally geodesic
subvarieties \cite[Theorem 1.1]{Servan}.
More recently, Hu--Zuo proved that $\M_{g,n}$ contains
only finitely many closed algebraic WP totally geodesic
curves \cite[Theorem A]{HZ}.
A key step in their proof is that every such curve is indeed 
an arithmetic quadratic Teichm\"uller curve
\cite[Theorem B]{HZ}.

	For families over curves, Hodge theory offers several ways to recognize geodesics.
	Viehweg--Zuo used maximal Higgs fields and equality in the Arakelov inequality to characterize certain Shimura curves in the moduli space $\mathcal A_g$ of principally polarized Abelian varieties \cite{VZ03,VZ04}.
	M\"oller characterized Teichm\"uller curves generated by Abelian differentials by the existence of a rank-two subvariation of the weight-one PVHS with maximal Higgs field \cite[Theorem 5.3]{MoVHS}.
	Hu--L\"u--Zuo showed that Arakelov equality for a line subbundle of a pluricanonical direct image gives rise to a Teichm\"uller curve \cite{HLZ}.
	
	M\"oller--Viehweg characterized Kobayashi geodesic curves in $\mathcal A_g$ by the splitting of the logarithmic cotangent Kodaira--Spencer map after a suitable finite cover \cite[Theorem 1.2]{MV}.
	Motivated by this result, Viehweg raised the corresponding question in higher dimension bases. We state his question in dual form.

    \begin{questionno}
        [{\cite[\S8, Question IV]{Vie}}]
        Let $\overline{\mathcal A}_g$ be a smooth toroidal compactification of a fine level cover of $\mathcal A_g$, with boundary $\Delta_{\mathcal A_g}$.
	Consider an embedding $\varphi:Y\hookrightarrow\overline{\mathcal A}_g$ of a smooth projective variety with normal crossings boundary $S=(\varphi^{-1}\Delta_{\mathcal A_g})_{\mathrm{red}}$, and put $Y^\circ=Y\setminus S$.
	Under the positivity assumptions in \cite[Assumptions 6.1, $(\star)$]{Vie}, can the splitting of the logarithmic cotangent map
	\[ (d\varphi_{\log})^\vee:\varphi^*\Omega^1_{\overline{\mathcal A}_g}(\log\Delta_{\mathcal A_g})\longrightarrow\Omega_Y^1(\log S) \]
	 be characterized in terms of the induced variation of Hodge structure or a suitable notion of total geodesy of $Y^\circ$ in $\mathcal A_g$?
    \end{questionno}
	
	\subsection{Main results}
	In this paper, we study the analogous question for $\M_{g,n}$ equipped with the Teichm\"uller metric.
	Let $\overline{\M}_{g,n}$ be the Deligne--Mumford compactification of $\M_{g,n}$ by stable pointed curves \cite{DM,Knudsen}.
	Write $\Delta=\overline{\M}_{g,n}\setminus\M_{g,n}$ with its reduced structure.
	The boundary $\Delta$ is then  a normal crossings divisor whose local branches correspond to the nodes of the stable curve \cite[Theorem 2.7]{Knudsen}.
	
	 Hu--Zuo characterized quadratic Teichm\"uller curves in $\mathcal{M}_{g,n}$  by the splitting of the logarithmic cotangent Kodaira--Spencer map \cite[Theorem C]{HZ}.
	Our first theorem   extends this criterion to arbitrary positive dimension.
	
	\begin{bigthm}\label{criterion}
		Let \(g,n\ge0\) satisfy \(2g-2+n>0\), and let \(N\subset\M_{g,n}\) be a positive-dimensional connected closed algebraic submanifold.
		Then the following are equivalent.
		\begin{enumerate}\renewcommand{\labelenumi}{(\roman{enumi})}
			\item \(N\) is Teichm\"uller totally geodesic.
			\item There is a connected finite \'etale cover
        $U\to N$ with a smooth projective compactification
        $B$ such that the moduli map extends to a morphism
        $\iota:B\to\overline{\M}_{g,n}$.
        The boundary
        $D:=B\setminus U=(\iota^{-1}\Delta)_{\mathrm{red}}$
        is a simple normal crossings divisor.
        The logarithmic cotangent Kodaira--Spencer map
        $$
        \KS:E:=\iota^*\Omega^1_{\overline{\M}_{g,n}}
        (\log\Delta)\longrightarrow\Omega^1_B(\log D)
        $$
        admits a holomorphic right inverse $s$,
        i.e., $\KS\circ s=\mathrm{Id}$.\end{enumerate}
	\end{bigthm}
	
	Here following  McMullen--Mukamel--Wright \cite[p. 958]{MMW}, we call  $N$ is \textit{Teichm\"uller totally geodesic} if every Teichm\"uller disk tangent to $N$ is contained in $N$.
	
We emphasize that condition (ii) of Theorem \ref{criterion}
does not require the a priori assumption that $D\ne\varnothing$.
Nevertheless, every positive-dimensional Teichm\"uller totally
geodesic subvariety of $\M_{g,n}$ is noncompact; see \cite[p. 2670]{LS}.

	We next apply Theorem \ref{criterion} to WP totally geodesic algebraic submanifolds.
	
	\begin{bigthm}
	\label{thm:wp}
		Let $g,n\ge0$ satisfy $2g-2+n>0$.
		Every positive-dimensional connected closed algebraic submanifold $N\subset\M_{g,n}$ that is WP totally geodesic is also Teichm\"uller totally geodesic.
		For each  pair $(g,n)$, there are only finitely many such $N$.
	\end{bigthm}
	
	The first assertion follows by extending the WP orthogonal splitting to the logarithmic bundles in Theorem \ref{criterion}.
	Finiteness then follows from Wright's theorem in complex dimension at least two \cite[Theorem 1.2]{Wright} and Hu--Zuo's theorem for curves \cite[Theorem A]{HZ}.
	The detailed proof of Theorem \ref{thm:wp} will be given in \S\ref{subsec:wp}.
	
We now give three geometric consequences of
Theorem~\ref{thm:wp}, concerning
\begin{itemize}
    \item covering constructions,
    \item a dimension bound and its equality case,
    \item the equivalence of WP and Teichm\"uller total
    geodesy in sufficiently high dimension.
\end{itemize}

Let $\mathcal T_{g,n}$ denote the Teichm\"uller space of
a closed oriented surface of genus $g$ with $n$ ordered
marked points.
By a \emph{lift} of $N\subset\M_{g,n}$ we mean a connected
component of its inverse image under the natural projection
$\mathcal T_{g,n}\to\M_{g,n}$.

We recall the terminology of Serv\'an
\cite[Definition 6.1]{Servan}.
For a smooth pointed curve $(C,\Sigma)$, we write
$\mathcal T(C,\Sigma)$ for the Teichm\"uller space of
the underlying oriented surface of $C$ with marked set
$\Sigma$.
Let $h:C_1\to C_2$ be a finite orientation-preserving
branched covering of the underlying surfaces of two
smooth pointed curves $(C_1,\Sigma_1)$ and $(C_2,\Sigma_2)$
such that
$$
h^{-1}(\Sigma_2)=\Sigma_1\cup\operatorname{Ram}(h).
$$
Pulling back complex structures gives a
\emph{totally marked covering construction}
$$
f_h:\mathcal T(C_2,\Sigma_2)
\longrightarrow\mathcal T(C_1,h^{-1}(\Sigma_2)).
$$
A \emph{covering construction} is obtained by composing
$f_h$ with the forgetful map to $\mathcal T(C_1,\Sigma_1)$,
which forgets the marks in
$\operatorname{Ram}(h)\setminus\Sigma_1$.

Serv\'an proved that the image of every totally marked
covering construction is WP totally geodesic
\cite[Proposition 6.9]{Servan}.
He further asked whether every WP totally geodesic
subvariety arises from a covering construction
\cite[Question 1.5]{Servan}.

\begin{bigcor}\label{cor:wp-covering}
    Let $N\subset\M_{g,n}$ be a positive-dimensional
    connected closed algebraic submanifold.
    \begin{enumerate}
    \renewcommand{\labelenumi}{(\roman{enumi})}

        \item If $N$ is WP totally geodesic and
        $\dim N\ne2$, then every lift of $N$ is the
        image of an entire Teichm\"uller space under
        a covering construction.

        \item If $N$ is WP totally geodesic and
        $N\ne\M_{g,n}$, then
        $$
        \dim N\le 2g-1+\left\lfloor\frac n2\right\rfloor.
        $$
        For $\dim N\ge3$, equality holds if and only if
        a lift of $N$ arises from a covering construction
        induced by a double cover
        $h:(C_1,\Sigma_1)\longrightarrow
        (\mathbb P^1,\Sigma_2)$
        whose deck involution $\tau$ satisfies $|\Sigma_1\cap\operatorname{Fix}(\tau)|\le1.$ In particular, for $g\ge3$, the hyperelliptic
        locus is the unique proper WP totally geodesic
        subvariety of dimension $2g-1$ in $\M_g$.

        \item If $\dim N\ge\max\{3,g+n/2\}$, then $N$
        is WP totally geodesic if and only if it is
        Teichm\"uller totally geodesic.

    \end{enumerate}
\end{bigcor}

We expect that every WP totally geodesic surface in $\mathcal{M}_{g,n}$ also arises from a covering construction,
although our present methods do not suffice to establish this.

\begin{proof}[Proof of Corollary \ref{cor:wp-covering}]
Part (i) follows from \cite[Corollary 5.4]{HZ} for $\dim N=1$
and from Theorem \ref{thm:wp} and \cite[Theorem 1.1]{Jia}
for $\dim N\ge3$.

By Theorem \ref{thm:wp}, it suffices for (ii) and (iii)
to consider a Teichm\"uller totally geodesic
$N\subsetneq\M_{g,n}$.
For $\dim N\le2$, the bound in (ii) follows from $\dim N\le3g-4+n$.
Suppose $\dim N\ge3$, and let $h:C_1\to C_2$ be the covering
given by \cite[Theorem 1.1]{Jia}.
Write $d=\deg h\ge2$, $g_2=g(C_2)$ and $n_2=|\Sigma_2|$,
so that $\dim N=3g_2-3+n_2$.
Let $u$ be the number of unmarked ramification points.
The Riemann--Hurwitz
formula gives
\[
2g-2+n=d(2g_2-2+n_2)-u,\quad n+2u\le dn_2.
\]
Combining these relations, we obtain (cf. \cite[(3.7)]{Jia})
\begin{equation}\label{eq:cover-dimension}
4g-4+n=d(\dim N+g_2-1)+(dn_2-n-2u)\ge2(\dim N-1).
\end{equation}
This proves the bound in (ii).
Equality in (ii) implies $4g-4+n-2(\dim N-1)\le1$,
forcing $d=2$ and $g_2=0$.
In this case $dn_2-n-2u$ counts the marked ramification
points, so equality holds precisely when at most one
ramification point is marked.
For $n=0$, these double covers give exactly the
hyperelliptic locus.

For (iii), the assumption $2\dim N\ge2g+n$ and
\eqref{eq:cover-dimension} give $d\le4$.
If $d=3$, then $u\le n_2$, and hence
\[
2g-2+n=2\dim N+n_2-u\ge2\dim N,
\]
a contradiction.
If $d=4$, then $g_2=n=0$ and $dn_2=2u$.
Thus, for every $y\in\Sigma_2$, the fiber $h^{-1}(y)$ consists of exactly two ramification points, each of ramification index two.
Since $C_2\simeq\mathbb P^1$, the local monodromies
generate a transitive subgroup of $S_4$
\cite[Lemma 2.1(a)]{EKS}.
As they are all double transpositions, this subgroup must be the Klein four-group.
Hence $h$ is a regular covering in both cases $d=2,4$, and its deck group preserves $\Sigma_1$.
The conclusion follows from
\cite[Corollary 6.7]{Servan}.
\end{proof}

\subsection{Comparison and idea of the proofs}
Hu--Zuo established the one-dimensional case of Theorem \ref{criterion} \cite[Theorem C]{HZ}.
Their proof relies on the uniformizing Higgs bundle of the base curve and the Viehweg--Zuo cyclic covering construction.
In higher dimensions, the uniformization of the base becomes considerably more subtle.
We therefore use the Teichm\"uller geometry of quadratic differentials, which requires no a priori description of the universal cover of the base.

\medskip

For a marked pointed curve $(C,\Sigma_C)$, a quadratic differential
on $C$ is a section
\[
q\in Q(C):=H^0(C,K_C^{\otimes2}(\Sigma_C))
\simeq T_C^*\mathcal T_{g,n}.
\]
The area functional $\A(q):=\int_C|q|$ defines the Finsler norm
dual to the Teichm\"uller norm on $T_C\mathcal T_{g,n}$.

We first establish two fundamental properties of the area functional $\A(\cdot)$.
The collar estimates in Lemma \ref{collar} describe its asymptotic
behavior near the Deligne--Mumford boundary.
Proposition \ref{jet} gives a second variation formula for $\A$
and characterizes the unique minimizing variation direction.

\begin{figure}[htbp]
    \centering
    \begin{tikzpicture}[
        proof diagram, y=1.80cm,
        conclusion/.style={fill=black!5, draw=black!85, line width=.65pt}
    ]
        \node (lifts)  at (-1,0) {Interior splitting\\ \cite{BS}};
        \node (collar) at ( 0,0) {Collar estimates\\Lemma \ref{collar}};
        \node (limits) at ( 1,0) {Boundary limits\\Proposition \ref{prop:limblock}};

        \node[conclusion] (forward) at (-1,-1)
            {$(\mathrm{i})\Rightarrow(\mathrm{ii})$  in Theorem \ref{criterion}\\Logarithmic splitting};
        \node (jets) at (0,-1)
            {Minimizing jets\\Proposition \ref{jet}};
        \node (equal) at (1,-1)
            {Propagation of norm $R$\\Lemma \ref{lem:propagation}};

        \node (disks) at (-1,-2)
            {Teichm\"uller disks\\Proposition \ref{disks}};
        \node[conclusion] (reverse) at (0,-2)
            {$(\mathrm{ii})\Rightarrow(\mathrm{i})$ in Theorem \ref{criterion}  \\Total geodesy, \S\ref{sec:proofthmA}};
        \node (divisor) at (1,-2)
            {Noncontracted divisor\\Lemma \ref{lem:reduction}};

        \draw[proof arrow] (lifts) -- (forward);
        \draw[proof arrow] (collar) -- (forward);
        \draw[proof arrow] (collar) -- (limits);
        \draw[proof arrow] (limits) -- (equal);
        \draw[proof arrow] (jets) -- (equal);
        \draw[proof arrow] (jets) -- (disks);
        \draw[proof arrow] (equal) -- (divisor);
        \draw[proof arrow] (divisor) -- (reverse);
        \draw[proof arrow] (disks) -- (reverse);
    \end{tikzpicture}
    \caption{The two implications in Theorem \ref{criterion}.}
    \label{fig:proof-A}
\end{figure}
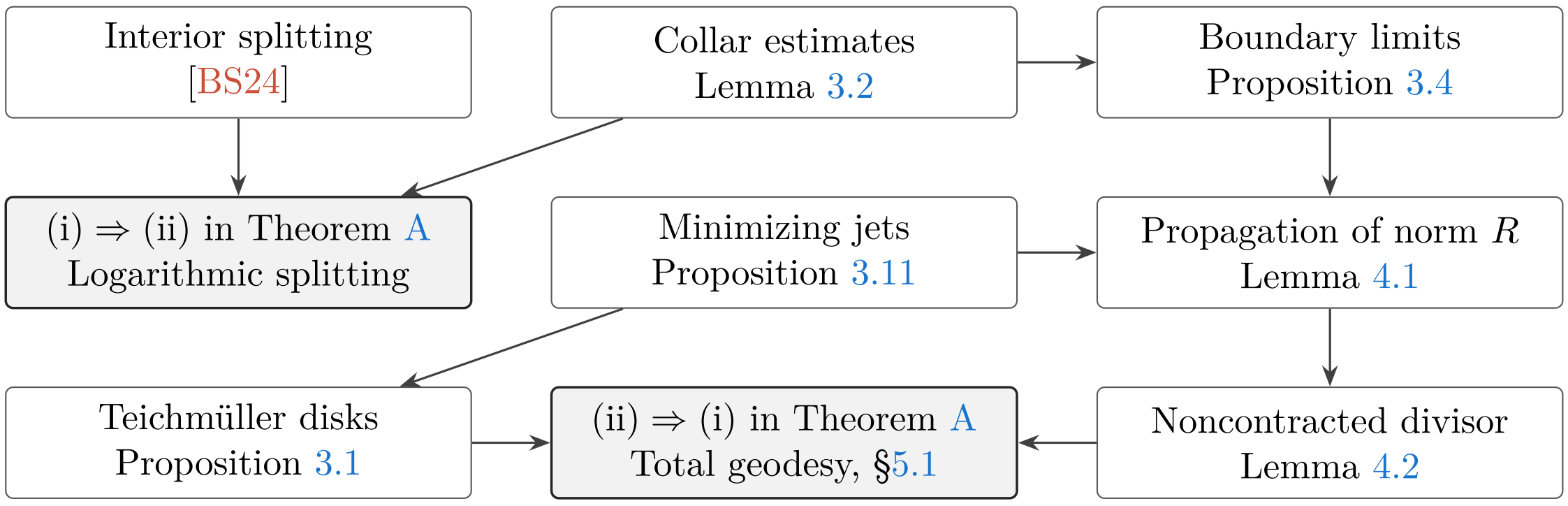

	Figure \ref{fig:proof-A} summarizes the two implications in Theorem \ref{criterion}. For (i) $\Rightarrow$ (ii) in Theorem \ref{criterion}, results of Benirschke--Serv\'an \cite[Proposition 3.1 \& Corollary 3.2]{BS} gives a holomorphic splitting of the cotangent Kodaira--Spencer map over the interior.
We then use the collar estimates in Lemma \ref{collar} to extend this splitting across the boundary.

	For (ii) $\Rightarrow$ (i) in Theorem \ref{criterion},
put $P=s\KS$ and $R=\sup_{p\in U}\|P_p\|_1$.
Proposition \ref{disks} reduces the proof of Teichm\"uller
total geodesicity to showing that $R=1$.
To show that $R$ is finite, we study the behavior of $P$
near the boundary.
After rescaling the node coefficients, we obtain a block
diagonal limit along a subsequence
(Proposition \ref{prop:limblock}).

Suppose that $R>1$.
Lemma \ref{lem:propagation} rules out the possibility that
$\|P_p\|_1=R$ at an interior point $p$, reducing the problem to the
boundary behavior of $P$.
Lemmata \ref{lem:propagation} and \ref{lem:reduction} further show
that the node block $\Pnod$ attains weighted norm $R$ along some
noncontracted boundary divisor of $B$.
This reduction allows us to exclude the possibility of $R>1$
at the boundary as well, thereby completing the proof.

	\medskip
   
	This paper is organized as follows.
	\begingroup
	\small
	\setlength{\parskip}{0pt}
	\setcounter{tocdepth}{2}
	\tableofcontents
	\endgroup
	\Needspace{8\baselineskip}
	
	\begingroup
	\setlength{\parskip}{3pt plus 1pt}
	\renewcommand{\labelenumi}{\upshape(\theenumi)}
	\renewcommand{\labelitemi}{$\bullet$}
	\newcommand{\numitems}{\renewcommand{\theenumi}{\arabic{enumi}}}
	\newcommand{\alphitems}{\renewcommand{\theenumi}{\alph{enumi}}}
	\newcommand{\romanitems}{\renewcommand{\theenumi}{\roman{enumi}}}

	\section{Stable curves and the logarithmic Kodaira--Spencer map}\label{sec:notation}
	
	In this section, we study the behavior of the logarithmic Kodaira--Spencer map along the boundary. We first recall the description of quadratic differentials on stable pointed curves. We then explain how the logarithmic differential of the moduli map is related to that of the partially normalized family.
	
	Let $B$ be a smooth projective variety and let $\iota:B\to\overline{\M}_{g,n}$ be a morphism such that $D=(\iota^{-1}\Delta)_{\mathrm{red}}$ is a simple normal crossings divisor.
	Let $f:X\to B$ be the induced stable pointed family and let $\Sigma$ be the divisor of its marked sections.
	For $p\in B$, write $C_p=f^{-1}(p)$ and let $I(p)$ index its nodes.
	See also \cite[\S\S1--4, 8--9, 11]{HK}.
	
	\subsection{Stable curves, normalization, and boundary strata}\label{subsec:stable}
	Recall that a \emph{node} is a singularity analytically isomorphic to $xy=0$.
	Its normalization replaces the crossing by two separate smooth branches, with one distinguished point on each.
	
	\begin{definition}
		\label{def:stable-pointed}
		Let $C$ be a connected proper nodal curve with marked points in its smooth locus, and let $\Sigma_C$ be the divisor of these marked points.
		\begin{enumerate}\numitems
			\item The normalization of $C$ is the finite morphism
			$$
			\nu_C:\widetilde C=\coprod_A C_A\to C
			$$
			obtained by separating the two branches at every node.
			Each $C_A$ is a smooth connected curve of genus $g_A$.
			Every node has two preimages under $\nu_C$, and gluing these pairs recovers $C$.
			The preimages of a separating node lie on different components of $\widetilde C$, while the two preimages of a self-node lie on the same component.
			
			\item On each component $C_A$, write
			$$
			Z_A=\nu_C^{-1}(\operatorname{Sing}C)\cap C_A,\quad
			\Sigma_A=(\nu_C|_{C_A})^*\Sigma_C.
			$$
			We regard $Z_A$ as a reduced divisor and call the points of $Z_A+\Sigma_A$ the distinguished points of $C_A$.
			Set $n_A=\deg(Z_A+\Sigma_A)$.
			
			\item The pointed curve $C$ is \emph{stable} if $2g_A-2+n_A>0$ for every component $C_A$.
			This condition ensures that the automorphism group of the pointed curve is finite.
		\end{enumerate}
	\end{definition}
	
	Fix a stable pointed fiber $C$ with node index set $I=\{1,\ldots,r\}$. Set
	$$
	Q(C):=H^0(C,\omega_C^{\otimes2}(\Sigma_C)),
	$$
	where $\omega_C$ is the dualizing sheaf of $C$.
	The following lemma relates $Q(C)$ to the spaces of quadratic differentials on the components $C_A$. See Hubbard--Koch \cite[proof of Proposition 4.1]{HK}.
	
	\begin{lemma}
		\label{lem:node-coefficients}
		Let $a_i(q)$ denote the common double-pole coefficient of $q$ on the two branches at the $i$-th node.
		\begin{enumerate}\romanitems
			\item There is a natural exact sequence
			\begin{equation}\label{eq:quadratic-residue-sequence}
				0\longrightarrow\Qbd(C)\longrightarrow Q(C)
				\xrightarrow{\ \boldsymbol{\mathrm a}\ }\C^I\longrightarrow0,
				\quad \boldsymbol{\mathrm a}(q)=(a_i(q))_{i\in I}.
			\end{equation}
			\item On the normalization, the kernel is given by
			\begin{equation}\label{eq:bounded-space}
				\Qbd(C)=\bigoplus_A Q_A,\quad
				Q_A:=H^0(C_A,K_{C_A}^{\otimes2}(Z_A+\Sigma_A)).
			\end{equation}
		\end{enumerate}
	\end{lemma}
	
	We now vary the pointed components while keeping the gluing pattern fixed.
	
	The boundary strata of $\overline{\M}_{g,n}$ are indexed by \emph{stable dual graphs} $\Gamma$, which encode the gluing patterns of the normalized pointed components \cite[\S1.1]{BDR}.
	For a fixed $\Gamma$, labeling the components and the branches at the nodes gives a finite cover
	$$
	\prod_A\M_{g_A,n_A}\longrightarrow\Delta_\Gamma,
	$$
	where $\Delta_\Gamma$ denotes the stratum of curves with dual graph $\Gamma$.
	The map glues the node markings in pairs prescribed by $\Gamma$.
	Further degeneration of the pointed components takes place in $\prod_A\overline{\M}_{g_A,n_A}$, with this pairing retained.
	
	\subsection{Closed strata and partial normalization}\label{subsec:strata}
	As the pointed components degenerate, new nodes may appear. We explain which nodes to separate in the family over a closed stratum of $D$.
	
	Write $D=\bigcup_\alpha D_\alpha$.
	For a nonempty index set $J$, let $S$ be a connected component of $\bigcap_{\alpha\in J}D_\alpha$, and put
	$$
	S^\circ:=S\setminus\bigcup_{\beta\notin J}D_\beta,\quad
	\partial S:=S\setminus S^\circ.
	$$
	The closed stratum $S$ is smooth, compact and of dimension $\dim B-|J|$, and $\partial S$ is its remaining normal-crossing boundary.
	
	\begin{definition}
		\label{def:persistent-nodes}
		Let $C_p$ be a fiber over $S$.
		\begin{itemize}
			\item A \emph{persistent node} of $S$ is a node present in the general fiber over $S$.
			Such a node remains at every point of $S$.
			\item A \emph{new node} appears only at a further degeneration in $\partial S$.
		\end{itemize}
	\end{definition}
	
	The locally defined persistent nodes, their two branches, and their partially normalized connected components have finite permutation monodromy.
	Pass to a connected finite \'etale labeling cover of $S$ to eliminate this finite monodromy.
	We continue to write $S$ for this cover, which remains compact. We keep the same notation for all pullbacks to $S$.
	
	Write $I_S$ for the set of persistent nodes on $S$.
	
	Separating just the persistent nodes in the family $X|_S$ defines a morphism
	\begin{equation}\label{eq:boundary-family-map}
		j:S\longrightarrow\mathcal Z_S:=\prod_A\overline{\M}_{g_A,n_A},
		\quad j(S^\circ)\subset\prod_A\M_{g_A,n_A}.
	\end{equation}
	Explicitly, $j(p)$ is the tuple of isomorphism classes of the partially normalized pointed components of $C_p$.
	\begin{enumerate}\alphitems
		\item On $S^\circ$ we have $I(p)=I_S$. The components are smooth and this is the full normalization.
		\item On $\partial S$ the new nodes indexed by $I(p)\setminus I_S$ are retained in the pointed components.
	\end{enumerate}
	
	\subsection{Plumbing coordinates, adapted frames, and vanishing orders}\label{subsec:frames}
	We now describe the coefficients in \eqref{eq:quadratic-residue-sequence} as the curve varies.
	
	Fix $p_0\in D$ and label the $r$ nodes of $C_{p_0}$ by $I=I(p_0)=\{1,\ldots,r\}$.
	Choose local holomorphic plumbing coordinates $t_1,\ldots,t_r$ near $\iota(p_0)$ such that $\Delta=\{t_1\cdots t_r=0\}$ on this neighborhood.
	Near the $i$-th node the universal family has equation
	\begin{equation}\label{eq:plumb}
		x_i y_i=t_i.
	\end{equation}
	Near the same node, the family $f:X\to B$ has local equation $xy=t_i(p)$, where we write $t_i(p)$ for $(t_i\circ\iota)(p)$.
	
	Since the marked sections are disjoint from the nodes, a local section of $\omega_{X/B}^{\otimes2}(\Sigma)$ has the form
	$$
	q=F(x,y,p)\left(\frac{dx}{x}\right)^2
	=F(x,y,p)\left(\frac{dy}{y}\right)^2,
	$$
	where $F$ is holomorphic on the local total space and the differentials are taken relative to $B$.
	When $t_i(p)=0$, the restrictions of $q$ to the two branches are
	$$
	q_x=\left(\frac{a(p)}{x^2}+\frac{c_x(p)}{x}+O(1)\right)dx^2,\quad
	q_y=\left(\frac{a(p)}{y^2}+\frac{c_y(p)}{y}+O(1)\right)dy^2.
	$$
	The \emph{double-pole coefficient} is $a(p)=F(0,0,p)$, while the simple-pole coefficients $c_x(p)$ and $c_y(p)$ may differ.
	For $t_i(p)\ne0$, let $a_i(q)(p)$ be the constant Laurent coefficient of $F(x,t_i(p)/x,p)$. Integration on a fixed circle shows that it extends holomorphically with value $F(0,0,p)$ at $t_i(p)=0$.
	
	As $p$ varies in $B$, the spaces $Q(C_p)$ form the holomorphic bundle
	$$
	E=f_*\bigl(\omega_{X/B}^{\otimes2}(\Sigma)\bigr),\quad
	\operatorname{rank}E=3g-3+n.
	$$
	
	\begin{definition}
		\label{def:bounded-subbundle}
		For $S$ as in \S\ref{subsec:strata}, let $E_{\mathrm{bd},S}$ be the subbundle of $E|_S$ defined by
		$$
		(E_{\mathrm{bd},S})_p:=\{q\in Q(C_p):a_i(q)=0\ \text{for every }i\in I_S\}.
		$$
	\end{definition}
	
	For each $p\in S$, the quadratic differentials in $(E_{\mathrm{bd},S})_p$ are $L^1$-bounded near each persistent node.
	Thus $(E_{\mathrm{bd},S})_p=\Qbd(C_p)$ on $S^\circ$. On $\partial S$ the definition imposes no vanishing condition at the new nodes.
	
	\begin{definition}
		\label{def:adapted-frame}
		A local frame of $E$ near $p_0$
		\begin{equation}\label{eq:frame}
			\sigma_1,\ldots,\sigma_r,\quad \tau_1,\ldots,\tau_{3g-3+n-r}
		\end{equation}
		is called \emph{adapted} if, for each $j\in I$,
		$$
		a_j(\sigma_i)=\delta_{ij},\quad a_j(\tau_k)=0\quad\text{throughout the neighborhood}.
		$$
	\end{definition}
	
	Such a frame exists locally by \eqref{eq:quadratic-residue-sequence}. At $p_0$ the $\tau_k$ form a basis of $\Qbd(C_{p_0})$.
	Then every local section of $E$ near $p_0$ has a unique expansion
	\begin{equation}\label{eq:adapted-frame}
		q=\sum_{i\in I} a_i(q)\sigma_i+\sum_{k=1}^{3g-3+n-r}b_k(q)\tau_k,
	\end{equation}
	where $a_i(q)$ and $b_k(q)$ are local holomorphic functions.
	The frame coordinate $a_i(q)(p)$ is defined even when $t_i(p)\ne0$. Along $t_i=0$ it is the double-pole coefficient at the $i$-th node.
	
	At $p$ near $p_0$, we define the coefficient vectors
	$$
	\boldsymbol{\mathrm a}(q(p)):=(a_i(q)(p))_{i\in I},\quad
	\boldsymbol{\mathrm b}(q(p)):=(b_k(q)(p))_{k=1}^{3g-3+n-r}.
	$$
	
	We next record the vanishing orders of the plumbing parameters along the components of $D$.
	On $B$, choose local coordinates $z_1,\ldots,z_d$ with $D=\{z_1\cdots z_\rho=0\}$ and $D_\alpha=\{z_\alpha=0\}$ for $1\le\alpha\le\rho$.
	Since the zero divisor of $t_i\circ\iota$ is supported on $D$, we have
	\begin{equation}\label{orders}
		\begin{aligned}
			t_i\circ\iota&=u_i\prod_{\alpha=1}^{\rho}z_\alpha^{m_{i\alpha}},
			\quad u_i\in\mathcal O_{B,p_0}^{\times},\\
			m_{i\alpha}&=\ord_{D_\alpha}(t_i\circ\iota)\ge0,\quad
			\boldsymbol{\mathrm m}_\alpha=(m_{i\alpha})_{i\in I}.
		\end{aligned}
	\end{equation}
	
	\begin{remark}
		The boundary $D$ also includes degenerations arising from collisions of marked points on fibers.
		In the stable limit, these marks are separated by additional rational components.
		The bundle $E$ has local adapted frames of the same form near these boundary points, so we treat these cases in the same way as other nodal degenerations \cite[\S\S4 \& 8]{HK}.
	\end{remark}
	
	\subsection{Logarithmic tangent spaces and the two quotient maps}\label{subsec:log}
	The vanishing orders in \eqref{orders} determine the images of the logarithmic Euler vectors.
	
	For $D=\{z_1\cdots z_\rho=0\}$, the logarithmic tangent bundle $T_B(-\log D)$ has frame
	$$
	z_1\frac{\partial}{\partial z_1},\ldots,z_\rho\frac{\partial}{\partial z_\rho},
	\frac{\partial}{\partial z_{\rho+1}},\ldots,\frac{\partial}{\partial z_d}.
	$$
	The bundle $E$ is the pullback of the logarithmic cotangent bundle of $\overline{\M}_{g,n}$ \cite[\S\S4, 9, 11]{HK}, so that
	$$
	E=\iota^*\Omega^1_{\overline{\M}_{g,n}}(\log\Delta),\quad
	E^\vee=\iota^*T_{\overline{\M}_{g,n}}(-\log\Delta).
	$$
	The logarithmic differential and its dual have types
	$$
	d\iota_{\log}:T_B(-\log D)\to E^\vee,\quad
	\KS=(d\iota_{\log})^\vee:E\to\Omega_B^1(\log D).
	$$
	
	Let $t_i$ be a local defining function of the $i$-th branch of $\Delta$.
	Then $\epsilon_i:=\iota^*\bigl(t_i\frac{\partial}{\partial t_i}\bigr)$ is a local section of $E^\vee$.
	Along $D_\alpha$, we obtain
	\begin{equation}\label{eq:Euler-orders}
		d\iota_{\log}\left(z_\alpha\frac{\partial}{\partial z_\alpha}\right)=\sum_i m_{i\alpha}\epsilon_i.
	\end{equation}
	
	To see how the pointed components vary, we quotient out the Euler directions at the persistent nodes.
	Let $S$ and $J$ be as in \S\ref{subsec:strata}. Put $I=I_S$ and define
	\begin{equation}\label{eq:FS}
		\mathcal F_S:=\bigoplus_{i\in I}\mathcal O_S\epsilon_i\subset E^\vee|_S.
	\end{equation}
	Then $\mathcal F_S$ is a \emph{flat bundle} on $S$.
	Write $\Delta_{\mathcal Z_S}$ for the complement of $\prod_A\M_{g_A,n_A}$ in $\mathcal Z_S$.
	
	\begin{remark}
		\label{rem:quotient-maps}
		Let $j$ be as in \eqref{eq:boundary-family-map}.
		\begin{itemize}
			\item Restricting logarithmic vector fields to $S$ gives two short exact sequences
			\begin{align}
				0\to\mathcal O_S^{|J|}\to T_B(-\log D)|_S
				&\xrightarrow{\rho_S}T_S(-\log\partial S)\to0,\label{eq:source-quotient}\\
				0\to\mathcal F_S\to E^\vee|_S
				&\xrightarrow{\pi_{\mathrm{bd}}}E_{\mathrm{bd},S}^\vee\to0,\label{eq:target-quotient}
			\end{align}
			where $\mathcal O_S^{|J|}:=\bigoplus_{\alpha\in J}\mathcal O_S \bigl(z_\alpha\frac{\partial}{\partial z_\alpha}\bigr)|_S$.
			
			\item By definition of $j$, $E_{\mathrm{bd},S}^{\vee}\cong j^*T_{\mathcal Z_S}(-\log\Delta_{\mathcal Z_S})$.
			Under this identification, the quotient maps satisfy
			\begin{equation}\label{eq:quotient-compatibility}
				\pi_{\mathrm{bd}}\circ d\iota_{\log}=dj_{\log}\circ\rho_S.
			\end{equation}
		\end{itemize}
	\end{remark}
	
	In Lemma \ref{pres} we use \eqref{eq:quotient-compatibility} to show that the dual projection preserves $\mathcal F_S$.
	
	\section{Projection norms and Teichm\"uller disks}\label{sec:disks}
	
	In this section, we prove (i) $\Rightarrow$ (ii) of Theorem \ref{criterion} and reduce the converse to the contractivity of a projection. We use collar estimates both to extend the splitting and to bound the projection norm.
	
	To state the main result of this section, assume (ii) of Theorem \ref{criterion} and set $P=s\KS$. For any $p\in U=B\setminus D$ and any quadratic differential $q$ of $C_p$, we define
	$$ \A(q):=\int_{C_p}|q|,\quad \|P_p\|_1:=\sup_{q\ne0}\frac{\A(P_pq)}{\A(q)},\quad R:=\sup_{p\in U}\|P_p\|_1. $$
	The area norm $\A(\cdot)$ is dual to the Teichm\"uller norm, and every nonzero \(q\in Q(C_p)\) has norming tangent \(\mu_q=[\bar q/|q|]\).
	
	Since $P$ fixes the nonzero image of $s$, its norm $\|P_p\|_1\geq 1$.
	We prove $R<\infty$ in \S\ref{subsec:blocks}.
	The following proposition, proved in \S\ref{subsec:contractive-disks}, reduces (ii)$\Rightarrow$(i) to $R=1$.
	
	\begin{proposition}
		\label{disks}
		If \(P=s\KS\) has norm $R=1$, every Teichm\"uller disk tangent to $N$ lies locally in its specified branch and entirely in the moduli image.
	\end{proposition}
	
	The proof of Proposition \ref{disks} compares the second variations of $\A(q)$ and $\A(Pq)$ at $Pq=q$ using the minimizing jet from \S\ref{subsec:jet}.
	
	\subsection{Collar estimates and extension of the splitting}\label{subsec:collar}
	The following area estimate does not need the splitting property (ii) of Theorem \ref{criterion}.
	We isolate the logarithmic contribution of each node to the area.
	
	Fix $p_0\in D$ and choose a sequence $p_n\in U$ with $p_n\to p_0$.
	Convergence $q_n\to q_0$ means convergence of the coefficients in \eqref{eq:adapted-frame}, or equivalently convergence in $E$.
	For $\boldsymbol{\mathrm q}=(q_A)\in\Qbd(C_{p_0})$, put $\Abd(\boldsymbol{\mathrm q}):=\sum_A\int_{C_A}|q_A|$.
	
	\begin{lemma}
		\label{collar}
		For fixed plumbing coordinates \eqref{eq:plumb}, choose an adapted frame of $E$ near $p_0$ as in \eqref{eq:frame}.
		\begin{enumerate}\numitems
			\item Let $q_n\in Q(C_{p_n})$ converge to $q_0\in Q(C_{p_0})$.
			Then the following limit is finite and depends only on $q_0$, independently of the approximating sequence $(p_n,q_n)$.
			\begin{equation}\label{fp}
				\operatorname{FP}(q_0):=\lim_{n\to\infty}\left(\A(q_n)-2\pi\sum_i|a_i(q_n)|\log\frac1{|t_i(p_n)|}\right).
			\end{equation}
			
			\item Let $\widetilde C_\delta$ be the normalization of $C_{p_0}$ with the disks $|\zeta|<\delta$ removed at the preimages of the nodes. Then
			\begin{equation}\label{eq:FP_normal}
				\operatorname{FP}(q_0)
				=\lim_{\delta\to0^+}\left(\int_{\widetilde C_\delta}|q_0|
				-4\pi\sum_i|a_i(q_0)|\log\frac1\delta\right).
			\end{equation}
			
			\item Let $W\subset B$ be a sufficiently small plumbing neighborhood of $p_0$.
			There is a constant $K\ge1$ such that for every holomorphic section $q$ of $E|_W$ and for all $p\in W\cap U$,
			$$
			K^{-1}\left(|\boldsymbol{\mathrm b}|+\sum_i|a_i|\log\frac1{|t_i(p)|}\right)
			\le\A(q(p))\le
			K\left(|\boldsymbol{\mathrm b}|+\sum_i|a_i|\log\frac1{|t_i(p)|}\right),
			$$
			where $|\boldsymbol{\mathrm b}|=\sum_k|b_k(q(p))|$ and $a_i=a_i(q(p))$.
		\end{enumerate}
	\end{lemma}
	
	\begin{proof}
		For (1) and (2), we compute the contribution of each collar to the area.
		For each frame element, subtracting the constant Laurent term yields $x_iG_i+y_iH_i$, where $G_i$ and $H_i$ are holomorphic. The estimate below is therefore uniform, since the frame coordinates of $q_n$ are bounded.
		On $A_{n,i}:=\{|t_i(p_n)|/\delta<|x_i|<\delta\}\subset C_{p_n}$, the coefficient of $q_n$ in $(d x_i/x_i)^2$ is $a_i(q_n)+O(|x_i|+|t_i(p_n)/x_i|)$.
		Thus, uniformly
		$$ \int_{A_{n,i}}|q_n|=2\pi|a_i(q_n)|\log\frac{\delta^2}{|t_i(p_n)|}+O(\delta). $$
		Near a marked section choose a fiber coordinate $z$ centered at the mark and write $q_n=F_n(z)\,dz^2/z$.
		The functions $F_n$ are uniformly bounded, so on the marked disk $|z|<\delta$, $q_n$ has area at most $2\pi\delta\sup|F_n|$, also on the central fiber.
		
		For fixed $\delta$ and sufficiently large $n$, the complements $C_{p_n}\setminus\bigcup_i A_{n,i}$ can be smoothly identified with $\widetilde C_\delta$, with their complex structures converging to that of $\widetilde C_\delta$.
		Since $q_n\to q_0$, convergence away from the marks and the uniform marked-disk estimate give
		$$ \int_{C_{p_n}\setminus\bigcup_i A_{n,i}}|q_n|\longrightarrow\int_{\widetilde C_\delta}|q_0|=4\pi\sum_i|a_i(q_0)|\log\frac1\delta+O(1+\delta). $$
		The factor $4\pi$ comes from the two preimages of each node, each contributing $2\pi|a_i(q_0)|\log(1/\delta)$.
		
		For fixed $\delta$, the expressions inside the limits in \eqref{fp} and \eqref{eq:FP_normal} differ by $O(\delta)+o_{n\to\infty}(1)$.
		Thus the sequence in \eqref{fp} is Cauchy, and letting $\delta\to0$ gives \eqref{eq:FP_normal}.
		
		We now deduce the uniform bounds in (3) from (1) and (2).
		If either uniform bound failed near $p_0$, choose $p_n\in U$ tending to $p_0$ and normalize $q_n\in Q(C_{p_n})$ so that $\A(q_n)\to0$ or $+\infty$ while
		\begin{align}\label{eq:normalization}
			|\boldsymbol{\mathrm b}(q_n)|
			+\sum_i|a_i(q_n)|\log\frac1{|t_i(p_n)|}
			=1.
		\end{align}
		After passing to a subsequence, $\boldsymbol{\mathrm b}(q_n)$ and $a_i(q_n)\log(1/|t_i(p_n)|)$ converge, while $a_i(q_n)\to0$.
		Thus $q_n\to q_{\mathrm{bd}}\in\Qbd(C_{p_0})$, and \eqref{fp} gives
		$$ \A(q_n)-2\pi\sum_i|a_i(q_n)|\log\frac1{|t_i(p_n)|}\longrightarrow\operatorname{FP}(q_{\mathrm{bd}})
		=\lim_{\delta\to0}
		\int_{\widetilde C_\delta}|q_{\mathrm{bd}}|=
		\Abd(q_{\mathrm{bd}}).$$
		Taking limits in \eqref{eq:normalization} and using the above equation, we see that $\A(q_n)$ tends to a finite positive number.
		This contradiction proves uniform bounds.
	\end{proof}
	
	We now apply the uniform comparison in Lemma \ref{collar} to the forward implication of Theorem \ref{criterion}.
	Starting with a Teichm\"uller totally geodesic $N$, we construct the splitting on the interior and use the area bound to extend it across the boundary.
	
	\begin{proof}[Proof of (i) $\Rightarrow$ (ii) of Theorem \ref{criterion}]
		\stepcounter{stepseries}
		\begin{step}
			The interior splitting.
		\end{step}
		For $C\in N$, let $\kappa_C:Q(C)\to T_C^*N$ be the cotangent Kodaira--Spencer map.
		For $\lambda\in T_C^*N$, define
		\begin{align}\label{eq:sN} s_C(\lambda):=q,\quad\text{where}\quad  \kappa_C(q)=\lambda\quad\text{and}\quad \A(q)=\min_{\kappa_C(q')=\lambda}\A(q'). \end{align}
		The minimum exists by finite dimensionality and is unique.
		By condition (i) and \cite[Proposition 3.1 \& Corollary 3.2]{BS}, these maps are complex linear and vary holomorphically with $C$.
		The construction is intrinsic and compatible with orbifold charts, so it defines a holomorphic splitting of $\kappa$ on $N$
		$$ s:\Omega_N^1\longrightarrow\Omega_{\M_{g,n}}^1|_N,\quad \KS\circ s=\mathrm{Id}. $$
		
		\begin{step}\label{step:normal-model}
			A normal projective compactification.
		\end{step}
		By the existence of compactified level covers \cite[Corollary 2.10]{BP}, choose a projective scheme $H$ with a representable finite surjective morphism $H\to\overline{\M}_{g,n}$ that is \'etale over $\M_{g,n}$.
		
		Let $U\subset H$ be a connected component of the inverse image of $N$, and pull back $s$ to this finite \'etale cover of $N$.
		Let $Y$ be the normalization of the closure of $U$ in $H$, with induced finite map $h:Y\to\overline{\M}_{g,n}$. Thus $h^{-1}(\M_{g,n})=U$.
		Put
		$$ D_Y:=(h^{-1}\Delta)_{\mathrm{red}},\quad E_Y:=h^*\Omega^1_{\overline{\M}_{g,n}}(\log\Delta). $$
		Here $E_Y$ is the regular quadratic bundle of the induced stable pointed family, as in \S\ref{subsec:log}.
		\begin{step}\label{step:extend}
			Extension across a general boundary point.
		\end{step}
		By \cite[Tags 0345 \& 0B8X]{Stacks}, choose an open smooth submanifold $U_1\supset U$ such that $Y\setminus U_1$ has codimension at least two.
		Since $h$ is finite, its restriction to each boundary divisor $D_0\subset Y\setminus U$ has differential $d(h|_{D_0})$ of rank $\dim Y-1$ at a general point \cite[Tag 07ND]{Stacks}.
		We choose $U_1$ so that this rank condition holds everywhere on $D_0\cap U_1$.
		Shrink $U_1$ further, removing a subset of codimension$\geq 2$ in $Y$, so that $D_Y\cap U_1$ is smooth with disjoint components.
		
		We now show that $d h_{\log}$ is injective on $U_1$.
		Fix $p\in D_0\cap U_1$ and choose a local coordinate $t$ near $p$ such that $D_0$ is defined by $t=0$.
		Near $h(p)$, let $\{t_i=0\}$ be a component of the boundary $\Delta$ through $h(p)$ such that $h^*t_i=u_it^{m_i}$, where $u_i$ are holomorphic units and $m_i>0$.
		Then
		$$ h^*\left(\frac{dt_i}{t_i}\right)=m_i\frac{dt}{t}+\frac{du_i}{u_i}. $$
		Thus $d h_{\log}$ is injective on $U_1$.
		
		We use this injectivity to estimate the growth of the splitting. Let $\lambda$ be a nonzero local holomorphic section of $\Omega^1_{U_1}(\log(D_Y\cap U_1))$ near $p_0\in D_0\cap U_1$.
		Since $(d h_{\log})^\vee$ is surjective, we may choose a local holomorphic section $q^\lambda$ of $E_Y|_{U_1}$ such that $(d h_{\log})^\vee(q^\lambda)=\lambda$.
		Lemma \ref{collar} and \eqref{eq:sN} give
		$$ \A(s\lambda)\le\A(q^\lambda)\le C\left(1+\log\frac1{|t|}\right). $$
		Choose a small neighborhood $W\subset U_1$ of $p_0\in D_0\cap U_1$ and a frame $(\sigma_i,\tau_k)$ of $E_Y|_W$ as in \eqref{eq:frame}.
		The coefficients of $s\lambda$ in this frame belong to $\mathcal O(W\cap U)$.
		The preceding area estimate $\A(s\lambda)=O(1+\log(1/|t|))$ implies that all coefficients, and hence $s\lambda$, extend holomorphically across $t=0$.
		Thus we have the extension
		$$ s:\Omega^1_{U_1}(\log(D_Y\cap{U_1}))\longrightarrow E_Y|_{U_1},\quad (d h_{\log})^\vee\circ s=\mathrm{Id}. $$
		\begin{step}\label{step:resolution}
			A log resolution.
		\end{step}
		By \cite[Theorem 4.4]{GKK}, we may take a functorial projective log resolution $\pi:B\to Y$ that is an isomorphism over $U_1$, and set
		$$ D:=(\pi^{-1}D_Y)_{\mathrm{red}}=B\setminus U,\quad \iota:=h\circ\pi,\quad E:=\pi^*E_Y. $$
		The sheaf $\pi_*T_B(-\log D)$ is reflexive by \cite[Corollary 4.7]{GKK}.
		Since $E_Y^\vee$ is locally free and $Y\setminus U_1$ has codimension at least two, the dual splitting extends uniquely to
		$$ s^\vee:E_Y^\vee\longrightarrow\pi_*T_B(-\log D). $$
		Adjunction gives $s^\vee:E^\vee\to T_B(-\log D)$, with $s^\vee\circ d\iota_{\log}=\mathrm{Id}$ on $U$ and hence on $B$ by density.
		Dualizing yields
		$$ s:\Omega_B^1(\log D)\longrightarrow E,\quad \KS\circ s=\mathrm{Id}. $$
		Thus the smooth projective pair $(B,D)$ satisfies (ii).
	\end{proof}
	
	\subsection{Boundary limits of the projection}\label{subsec:blocks}
	Assume (ii) of Theorem \ref{criterion}. To apply the collar estimate, we first show that $P=s\KS$ preserves the differentials bounded at the persistent nodes.
	
	The identity $\KS s=1$ implies that the maps
	$$ P=s\KS:E\to E, \quad P^\vee=d\iota_{\log}s^\vee:E^\vee\to E^\vee $$
	are projections, i.e. $P^2=P$ and $(P^\vee)^2=P^\vee$.
	
	Let $S$ be a connected closed stratum of $D$ with the labeling of \S\ref{subsec:strata}. Choose an adapted local frame of $E$ and define $(\boldsymbol{\mathrm b},\boldsymbol{\mathrm a})$ as in \eqref{eq:adapted-frame} near any fixed $p_0\in S^\circ$.
	For a local section $q$ of $E$, write
	\begin{equation}\label{eq:projection-blocks} \begin{pmatrix}\boldsymbol{\mathrm b}(Pq)\\\boldsymbol{\mathrm a}(Pq)\end{pmatrix} =\begin{pmatrix} \Pbd&\Pbdnod\\ \Pnodbd&\Pnod \end{pmatrix} \begin{pmatrix}\boldsymbol{\mathrm b}(q)\\\boldsymbol{\mathrm a}(q)\end{pmatrix}, \quad \Pnod=(p_{ij})_{i,j\in I}. \end{equation}
	
	The node coefficients are dual to the Euler directions up to a common nonzero factor.
	
	\begin{lemma}
		\label{pres}
		Let $\mathcal F_S$ be the Euler subbundle in \eqref{eq:FS}.
		\begin{enumerate}\alphitems
			\item The projection $P^\vee$ preserves $\mathcal F_S$.
			\item Under the flat basis $(\epsilon_i)$, the coefficient matrix of $P^\vee|_{\mathcal F_S}$ is a constant matrix.
		\end{enumerate}
	\end{lemma}
	
	\begin{proof}
		(a) Fix a constant persistent Euler vector $u$, for example $u=\epsilon_i$, and set
		$$ v:=\rho_S(s^\vee u)\in H^0(S,T_S(-\log\partial S)). $$
		The compatibility relation \eqref{eq:quotient-compatibility} gives
		\begin{equation}\label{eq:persistent-quotient} \pi_{\mathrm{bd}}(P^\vee u)=dj_{\log}(v). \end{equation}
		Thus by \eqref{eq:target-quotient}, the property $P^\vee u\in\mathcal F_S$ is equivalent to $P^\vee u\in\ker\pi_{\mathrm{bd}}$. Hence it suffices to prove $v\in \ker dj_{\log}$.
		
		Since $S$ is compact, a holomorphic vector field on $S$ defines a flow with one complex parameter.
		Denote this flow by $\Phi_\zeta$ for $\zeta\in\C$.
		Tangency to $\partial S$ makes each boundary component invariant under this flow. For $p\in S^\circ$ the orbit $\gamma_p(\zeta):=\Phi_\zeta(p)$ lies in $S^\circ$ for all finite $\zeta\in \mathbb C$.
		
		By \eqref{eq:boundary-family-map}, we can define the lifting map
		$$ \widetilde{j\circ\gamma_p}:\C\longrightarrow \prod_A\mathcal T_{g_A,n_A}. $$
		Every factor has a bounded Bers embedding \cite[Theorem 2.2]{McM}.
		Its coordinate functions are bounded entire functions, hence constant.
		Therefore $dj(v)=0$ on $S^\circ$.
		The section $dj_{\log}(v)$ is holomorphic on $S$, so it is zero everywhere by density.
		Equation \eqref{eq:persistent-quotient} now gives $P^\vee u\in\mathcal F_S$.
		
		(b) Write the restriction as $P^\vee\epsilon_i=\sum_{j\in I}f_{ij}(p)\epsilon_j$.
		All entries $(f_{ij})$ are globally defined holomorphic functions on $S$, so they are constant.
	\end{proof}
	
	By duality, Lemma \ref{pres} gives a block triangular form for $P$ along each boundary divisor.
	For an irreducible component $D_\alpha$ of $D$, define the annihilator subbundle by
	$$ (\mathcal F_{D_\alpha}^\perp)_p:=\{q\in E_p:\langle q,u\rangle=0\text{ for every }u\in(\mathcal F_{D_\alpha})_p\},\quad p\in D_\alpha. $$
	Since $E_{\mathrm{bd},D_\alpha}=\mathcal F_{D_\alpha}^\perp$, Lemma \ref{pres} gives $P(E_{\mathrm{bd},D_\alpha})\subset E_{\mathrm{bd},D_\alpha}$.
	In a local frame adapted to this subbundle, $P|_{D_\alpha}$ is of the form
	\begin{equation}\label{eq:divisor-blocks} P|_{D_\alpha}=\begin{pmatrix}\Pbd&\Pbdnod\\0&\Pnod\end{pmatrix}. \end{equation}
	This argument also applies when $D_\alpha$ is a point.
	
	To study $P$ as we approach the boundary, we rescale the node coefficients by the logarithmic factors in Lemma \ref{collar}.
	Let $W\subset B$ be a sufficiently small plumbing neighborhood of $p_0\in D$ and let $S$ be a closed stratum with $p_0\in S^\circ$.
	We assume $S$ is a component of $\cap_{\alpha\in J}D_\alpha$.
	For $p\in W\cap U$ and $q\in Q(C_p)$, put
	$$
	\Lambda(p):=\operatorname{diag}\bigl(\log(1/|t_i(p)|)\bigr),\quad
	\widehat{\boldsymbol{\mathrm a}}(q)=\Lambda(p)\boldsymbol{\mathrm a}(q).
	$$
	After this rescaling, with all blocks evaluated at $p$, we have
	\begin{equation}\label{eq:rescaled-blocks}
		\begin{aligned}
			\begin{pmatrix}\boldsymbol{\mathrm b}(Pq)\\ \widehat{\boldsymbol{\mathrm a}}(Pq)\end{pmatrix}
			&=\begin{pmatrix}\mathrm{Id}&0\\0&\Lambda(p)\end{pmatrix}\begin{pmatrix}\Pbd&\Pbdnod\\\Pnodbd&\Pnod\end{pmatrix}\begin{pmatrix}\mathrm{Id}&0\\0&\Lambda(p)^{-1}\end{pmatrix}\begin{pmatrix}\boldsymbol{\mathrm b}(q)\\ \widehat{\boldsymbol{\mathrm a}}(q)\end{pmatrix}\\
			&=\begin{pmatrix}\Pbd&\Pbdnod\Lambda(p)^{-1}\\\Lambda(p)\Pnodbd&\Lambda(p)\Pnod\Lambda(p)^{-1}\end{pmatrix}\begin{pmatrix}\boldsymbol{\mathrm b}(q)\\ \widehat{\boldsymbol{\mathrm a}}(q)\end{pmatrix}.
		\end{aligned}
	\end{equation}
	
	The off-diagonal blocks tend to zero. To describe the limiting norm, we equip $\Qbd(C_{p_0})\oplus\C^I$ with the norm
	$$ \|(\boldsymbol{\mathrm q},\widehat{\boldsymbol{\mathrm a}})\|_{\mathrm{lim}}:=\Abd(\boldsymbol{\mathrm q})+2\pi\sum_{i\in I}|\widehat a_i|. $$
	
	\begin{proposition}
		\label{prop:limblock}
		Fix $p_0\in D$ and choose $p_n\in W\cap U$ tending to $p_0$ such that
		$$
		\|P_{p_n}\|_1\longrightarrow L:=\limsup_{U\ni p\to p_0}\|P_p\|_1.
		$$
		\begin{enumerate}\romanitems
			\item After passing to a subsequence, the rescaled projection \eqref{eq:rescaled-blocks} along $p_n$ converges to a block diagonal operator
			$$
			P_{\mathrm{lim}}=\Pbd(p_0)\oplus\Pnodlim,
			$$
			where $\Pnodlim$ is the limit of the rescaled node blocks along this subsequence.
			
			\item The limiting norm satisfies
			$$
			L=\|P_{\mathrm{lim}}\|_{\mathrm{lim}}
			=\max\!\left\{\|\Pbd\|_{\mathrm{bd}},\|\Pnodlim\|_{\ell^1}\right\}{}<\infty,
			$$
			where $\Pbd=\Pbd(p_0)$ and
			\begin{equation}\label{eq:limnorm}
				\begin{aligned}
					\|\Pbd\|_{\mathrm{bd}}&:=\sup_{\boldsymbol{\mathrm q}\in\Qbd(C_{p_0})\setminus\{0\}}
					\frac{\Abd(\Pbd\boldsymbol{\mathrm q})}{\Abd(\boldsymbol{\mathrm q})},\\
					\|\Pnodlim\|_{\ell^1}&:=\sup_{\widehat{\boldsymbol{\mathrm a}}\ne0}
					\frac{\sum_i|(\Pnodlim\widehat{\boldsymbol{\mathrm a}})_i|}{\sum_i|\widehat a_i|}.
				\end{aligned}
			\end{equation}
			A block with zero domain has norm zero.
			\item The supremum $R=\sup_{p\in U}\|P_p\|_1$ is finite.
		\end{enumerate}
	\end{proposition}
	
	\begin{proof}
		For the matrix estimates in the first two steps we only use $p_n\to p_0$.
		\stepcounter{stepseries}
		\begin{step}
			The off-diagonal blocks.
		\end{step}
		Let $I$ be the index set of the nodes of $C_{p_0}$. Shrink $W$ so that the entries of $P$ in the original holomorphic frame are bounded and $\log\frac1{|t_i|}>1$ for all $i\in I$.
		By \eqref{orders},
		\begin{align}\label{eq:logexpan} \log\frac1{|t_i|}=\sum_\alpha m_{i\alpha}\log\frac1{|z_\alpha|}+\log\frac1{|u_i|}=\sum_\alpha m_{i\alpha}\log\frac1{|z_\alpha|}+O(1),\quad i\in I, \end{align}
		where the error is uniformly bounded on $W$.
		
		We prove that the matrix $\Lambda(p_n)\Pnodbd(p_n)$ in \eqref{eq:rescaled-blocks} tends to the zero matrix.
		Fix $i\in I$ and a bounded input $\tau_k$.
		For any $\alpha$ such that $m_{i\alpha}>0$, by \eqref{eq:divisor-blocks},
		$$ z_\alpha\mid (\Pnodbd)_{ik}\quad\text{on } W. $$
		Using the logarithmic expansion \eqref{eq:logexpan}, we obtain
		$$
		\begin{aligned}
			&\log\frac1{|t_i(p_n)|}\,|(\Pnodbd)_{ik}(p_n)|\\
			&\quad\le C|(\Pnodbd)_{ik}(p_n)|
			+C\sum_{\alpha:m_{i\alpha}>0}|z_\alpha(p_n)|\log\frac1{|z_\alpha(p_n)|}
			\longrightarrow0.
		\end{aligned}
		$$
		This proves the asserted matrix convergence.
		
		For the other off-diagonal block, it suffices to bound the entries of $\Pbdnod$. By the holomorphicity of $P$ on the compact set $B$, the entries of $\Pbdnod$ are bounded, so
		$$ \frac{(\Pbdnod)_{ki}}{\log(1/|t_i|)}\longrightarrow0. $$
		Thus $\Pbdnod(p_n)\Lambda(p_n)^{-1}\to0$ as well.
		
		\begin{step}
			The node block.
		\end{step}
		We estimate the entries of $\Lambda(p_n)\Pnod(p_n)\Lambda(p_n)^{-1}$ in \eqref{eq:rescaled-blocks}. Fix $i,j\in I$ and consider the terms with $m_{i\alpha}>0$.
		\begin{itemize}
			\item If $m_{j\alpha}>0$, the logarithmic term $\log(1/|z_\alpha|)=O(1+\log(1/|t_j|))$.
			\item If $m_{i\alpha}>0$ and $m_{j\alpha}=0$, \eqref{eq:divisor-blocks} gives $|p_{ij}|\le C|z_\alpha|$.
		\end{itemize}
		The logarithmic expansion \eqref{eq:logexpan} therefore gives along $p_n$
		$$ \begin{aligned} \log\frac1{|t_i|}\,|p_{ij}|&\le C+C\sum_{\alpha:m_{j\alpha}>0}m_{i\alpha}\log\frac1{|z_\alpha|}+C\sum_{\alpha:m_{i\alpha}>0,\ m_{j\alpha}=0}|z_\alpha|\log\frac1{|z_\alpha|}\\ &\le K_0\left(1+\log\frac1{|t_j|}\right). \end{aligned} $$
		Since $\log(1/|t_j|)>1$, every entry in the matrix $\Lambda(p_n)\Pnod(p_n)\Lambda(p_n)^{-1}$ is bounded for all $n$. Thus we may choose a convergent subsequence. Since $\Pbd(p_n)\to\Pbd(p_0)$, this proves (i).
		
		\begin{step}
			The limiting norm.
		\end{step}
		We now use the choice of $p_n$ in the statement. A priori, $L$ could be infinite.
		For each $n$, choose a nonzero quadratic differential $q_n\in Q(C_{p_n})$ such that $\A(P_{p_n}q_n)/\A(q_n)\ge\|P_{p_n}\|_1-1/n$.
		After normalizing, we have
		$$ \A(q_n)=1,\quad \A(P_{p_n}q_n)\longrightarrow L. $$
		Put $\widehat a_i(q_n):=a_i(q_n)\log(1/|t_i(p_n)|)$.
		The uniform estimate in Lemma \ref{collar} gives
		$$ |\boldsymbol{\mathrm b}(q_n)|+\sum_i|\widehat a_i(q_n)|\le K. $$
		After passing to a subsequence, we may therefore assume that $\boldsymbol{\mathrm b}(q_n)\to\boldsymbol{\mathrm b}$ and $\widehat{\boldsymbol{\mathrm a}}(q_n)\to\widehat{\boldsymbol{\mathrm a}}$.
		
		By taking limits in \eqref{eq:rescaled-blocks}, we get
		$$
		\bigl(
		\boldsymbol{\mathrm b}(P_{p_n}q_n),\ \widehat{\boldsymbol{\mathrm a}}(P_{p_n}q_n)\bigr)
		\longrightarrow\bigl(
		P_{\mathrm{bd}}\boldsymbol{\mathrm b},\ P_{\mathrm{nod}}^{\mathrm{lim}}\widehat{\boldsymbol{\mathrm a}}\bigr).
		$$
		In particular, $\widehat{\boldsymbol{\mathrm a}}(P_{p_n}q_n)$ converges and $P_{p_n}q_n$ converges to $P_{\mathrm{bd}}(\boldsymbol{\mathrm b})\in\Qbd(C_{p_0})$. By \eqref{fp}, we have
		$$ \A(P_{p_n}q_n)\longrightarrow \Abd(P_{\mathrm{bd}}\boldsymbol{\mathrm b})+2\pi\|P_{\mathrm{nod}}^{\mathrm{lim}}\widehat{\boldsymbol{\mathrm a}}\|_{\ell^1}. $$
		By \eqref{fp}, we have $\Abd(\boldsymbol{\mathrm b})+2\pi\|\widehat{\boldsymbol{\mathrm a}}\|_{\ell^1}=\lim\A(q_n)=1$. Thus
		$$ L=\lim_{n\to\infty}\A(P_{p_n}q_n)\leq \|\Pbd\|_{\mathrm{bd}}\Abd(\boldsymbol{\mathrm b})+2\pi\|P_{\mathrm{nod}}^{\mathrm{lim}}\|_{\ell^1}\|\widehat{\boldsymbol{\mathrm a}}\|_{\ell^1}\leq \|P_{\mathrm{lim}}\|_{\mathrm{lim}}<\infty. $$
		
		Conversely, for any vector $(\boldsymbol{\mathrm b}',\widehat{\boldsymbol{\mathrm a}}')$, we can choose $r_n\in Q(C_{p_n})$ such that
		$$
		(\boldsymbol{\mathrm b}(r_n),\widehat{\boldsymbol{\mathrm a}}(r_n))\to(\boldsymbol{\mathrm b}',\widehat{\boldsymbol{\mathrm a}}').
		$$
		Matrix convergence and Lemma \ref{collar} give
		$$
		\begin{aligned}
			\A(r_n)&\longrightarrow\Abd(\boldsymbol{\mathrm b}')+2\pi\|\widehat{\boldsymbol{\mathrm a}}'\|_{\ell^1},\\
			\A(P_{p_n}r_n)&\longrightarrow\Abd(P_{\mathrm{bd}}\boldsymbol{\mathrm b}')
			+2\pi\|P_{\mathrm{nod}}^{\mathrm{lim}}\widehat{\boldsymbol{\mathrm a}}'\|_{\ell^1}.
		\end{aligned}
		$$
		Passing to the limit in $\A(P_{p_n}r_n)\le\|P_{p_n}\|_1\A(r_n)$ and taking the supremum over nonzero $(\boldsymbol{\mathrm b}',\widehat{\boldsymbol{\mathrm a}}')$ gives $\|P_{\mathrm{lim}}\|_{\mathrm{lim}}\le L$, proving the equality.
		
		\begin{step}
			The global bound.
		\end{step}
		For any $p_0\in D$, we obtain that $\limsup_{U\ni p\to p_0}\|P_p\|_1$ is finite. By the compactness of $B$, $R$ is also finite.
	\end{proof}
	
	\begin{remark}
		The maximum in Proposition \ref{prop:limblock} comes from the direct sum decomposition. Indeed, block diagonality gives
		$$ \sup_{(\boldsymbol{\mathrm q},\widehat{\boldsymbol{\mathrm a}})\ne0}\frac{\|(\Pbd\boldsymbol{\mathrm q},\Pnodlim\widehat{\boldsymbol{\mathrm a}})\|_{\mathrm{lim}}}{\|(\boldsymbol{\mathrm q},\widehat{\boldsymbol{\mathrm a}})\|_{\mathrm{lim}}}=\max\left\{\|\Pbd\|_{\mathrm{bd}},\|\Pnodlim\|_{\ell^1}\right\}. $$
	\end{remark}
	
	\subsection{Second-order area variation and minimizing jets}\label{subsec:jet}
	In this subsection, we compute the Levi form of the area at $(C,q)$ with $q\ne0$. For each fixed $v\in T_C\mathcal T_{g,n}$, we identify the unique first jet above $v$ that minimizes this form. We use this uniqueness in the proof of Proposition \ref{disks}.
	
	Let $\pi_{g,n}:Q\mathcal T_{g,n}\to\mathcal T_{g,n}$ be the bundle projection.
	\begin{definition}
		A \emph{holomorphic first jet} at $(C,q)$ is a tangent vector $Z\in T_{(C,q)}Q\mathcal T_{g,n}$.
		We say that $Z$ lies \emph{above} $v\in T_C\mathcal T_{g,n}$ if $d\pi_{g,n}(Z)=v$.
		Every such jet is realized by a local holomorphic arc.
		
		For a real-valued $C^1$ function $F$ near $(C,q)$, with $q\ne0$, and a holomorphic arc $\gamma$ with $\gamma(0)=(C,q)$ and $\gamma'(0)=Z$, define the \emph{Levi form} of $F$ along $Z$ by
		$$ \mathcal L_ZF:=\liminf_{r\to0^+}\frac{1}{r^2}\left(\frac{1}{2\pi}\int_0^{2\pi}F(\gamma(re^{i\theta}))\,d\theta-F(\gamma(0))\right). $$
		For a $C^2$ function $F$, the limit exists and equals $\frac{\partial^2(F\circ\gamma)}{\partial t\,\partial\bar t}(0)$. See \cite[Ch. I, \S4.C.1, formula (4.10)]{Demailly}.
	\end{definition}
	
	We first verify that $\mathcal L_ZF$ depends only on the first jet $Z$ of the arc.
	Let $\gamma_1$ and $\gamma_2$ be holomorphic arcs through $(C,q)$ with the same first derivative $Z$.
	In local holomorphic coordinates on $Q\mathcal T_{g,n}$ centered at $(C,q)$, we have $\gamma_2(t)-\gamma_1(t)=t^2W+O(t^3)$ for some $W\in T_{(C,q)}Q\mathcal T_{g,n}$.
	Since $F$ is $C^1$ near $q$,
	$$ F(\gamma_2(t))-F(\gamma_1(t))=dF_{(C,q)}(t^2W)+o(|t|^2). $$
	Since $dF$ is real-linear, we have
	$$ \frac1{2\pi}\int_0^{2\pi}\bigl(F(\gamma_2(re^{i\theta}))-F(\gamma_1(re^{i\theta}))\bigr)\,d\theta=o(r^2). $$
	Dividing by $r^2$ and taking lower limits proves the asserted independence.
	In particular, since $\A$ is $C^1$ near every $(C,q)$ with $q\ne0$, we may compute $\mathcal L_Z\A$ along any arc representing $Z$.
	
	\begin{remark}
		Hu--L\"u--Zuo compute the Levi form of $\log\A$ on loci where the normalized cyclic covers form a smooth family, using Griffiths' curvature formula and the subbundle curvature formula \cite[Lemma 3.2]{HLZ}. Formula \eqref{energy} below computes the Levi form of $\A$ at every $q\ne0$.
	\end{remark}
	
	For the computation, we choose an arc along which the complex structure is fixed near the zeros of $q$ and the marked points.
	Let $v\in H^1(C,T_C(-\Sigma_C))$ be the image of $Z=\gamma'(0)$ under $T_{(C,q)}Q\mathcal T_{g,n}\to T_C\mathcal T_{g,n}$.
	By the Dolbeault--Poincar\'e lemma, we may represent $v$ by a smooth Beltrami differential $\xi$ vanishing near the marks and zeros of $q$.
	For $t\in\mathbb D$ small enough, the Beltrami forms $t\xi$ define a holomorphic family of pointed curves $C_t$, with $C_0=C$ and Kodaira--Spencer class $[\xi]$ at $t=0$.
	Choose a holomorphic section $q_t\in Q(C_t)$ with $q_0=q$ such that the arc $\gamma(t)=(C_t,q_t)$ has first jet $Z$.
	Using the smooth trivialization and a local coordinate $z$ on $C$, write
	\begin{equation}\label{eq:phi(t,z)}
		q_t=\phi(t,z)(d z+t\xi(z)\,d\bar z)^2,
	\end{equation}
	with area density $|\phi(t,z)|(1-|t\xi(z)|^2)\,dx\,dy$.
	
	To express the variation in terms of one-forms, we pass to the normalized double cover $\pi:Y\to C$ associated with $q\in H^0(C,K_C^{\otimes2}(\Sigma_C))\setminus\{0\}$, as in \cite[\S3.1]{HLZ}, retaining both components when $q$ is a square.
	Let $\eta\in H^0(Y,K_Y)$ be its root form, so that $\eta^2=\pi^*q$.
	We normalize the $L^2$ inner products on $Y$ by the factor $1/2$. In particular,
	$$ \|\eta\|_2^2:=\frac12\int_Y|\eta|^2=\A(q). $$
	
	Following \cite[Lemma 3.1]{HLZ}, lift $\xi$ away from the ramification points $\mathrm{Ram}(\pi)\subset Y$ by
	$$ \widetilde\xi(w):=\xi(\pi(w))\frac{\overline{\pi'(w)}}{\pi'(w)}\,d\bar w\otimes\frac{\partial}{\partial w},\quad z=\pi(w). $$
	The contraction $\widetilde\xi\mathbin{\lrcorner}\eta$ extends smoothly across $\mathrm{Ram}(\pi)$.
	Let $\tau$ be the deck involution of $\pi$. Since $\tau^*\widetilde\xi=\widetilde\xi$ and $\tau^*\eta=-\eta$, the contraction is anti-invariant.
	
	\begin{definition}
		As in \cite[\S3.1, (3.3)]{HLZ}, consider the harmonic projection onto $H^{0,1}(Y)\simeq H^1(Y,\mathcal O_Y)$.
		Since it commutes with $\tau^*$, it restricts to a projection $\mathscr H$ onto the $(-1)$-eigenspace $H^1(Y,\mathcal O_Y)^-$ of $\tau^*$.
		When $Y=C\sqcup C$, this is the space of pairs $(a,-a)$ with $a\in H^1(C,\mathcal O_C)$.
		Put
		\begin{equation}\label{eq:Kq(v)}
			\mathcal K_q(v):=\frac{\|\mathscr H(\widetilde\xi\mathbin{\lrcorner}\eta)\|_2^2}{\A(q)}.
		\end{equation}
		This definition depends only on $v=[\xi]$.
	\end{definition}
	
	For $\phi(t,z)$ defined in \eqref{eq:phi(t,z)}, write
	$$ \phi(t,z)=\phi_0(z)+t\phi_1(z)+t^2\phi_2(z)+O(t^3),\quad \phi_j(z):=\frac1{j!}\left.\frac{\partial^j\phi(t,z)}{\partial t^j}\right|_{t=0}. $$
	All coefficients have at most simple poles at the marks, and the remainder is $O(|t|^3)$ in $L^1$. Set
	$$ \chi:=\frac{\pi^*(\phi_1\,d z^2)}{2\eta}. $$
	This defines an anti-invariant $(1,0)$-form on $Y$ away from the zeros of $\eta$ and the preimages of the marks. It need not be $L^2$.
	
	\begin{lemma}
		\label{lem:area-variation}
		For the jet $Z$ represented by \eqref{eq:phi(t,z)}, we have
		\begin{equation}\label{energy}
			\begin{aligned}
				\partial_Z\A&:=\left.\frac{\partial}{\partial t}\bigl(\A(\gamma(t))\bigr)\right|_{t=0}
				=\langle\chi,\eta\rangle_2,\\
				\mathcal L_Z\A&=\|\chi\|_2^2-\|\widetilde\xi\mathbin{\lrcorner}\eta\|_2^2,
			\end{aligned}
		\end{equation}
		where the second identity is understood in $\mathbb R\cup\{+\infty\}$.
	\end{lemma}
	\begin{proof}[Proof]
		All integrals below are computed on $C$ in reference coordinates, with $dA_z=dx\,dy$.
		
		Since the factor $1-|t\xi|^2$ has zero first derivative at $t=0$, we have
		$$ \partial_Z\A=\frac12\int_C\frac{\phi_1(z)\overline{\phi_0(z)}}{|\phi_0(z)|}\,dA_z=\langle\chi,\eta\rangle_2. $$
		All terms above are finite.
		
		For the second variation, we write the two norms in \eqref{energy} as integrals over $C$.
		$$ \|\chi\|_2^2=\frac14\int_C\frac{|\phi_1(z)|^2}{|\phi_0(z)|}\,dA_z,\quad \|\widetilde\xi\mathbin{\lrcorner}\eta\|_2^2=\int_C|\xi(z)|^2|\phi_0(z)|\,dA_z. $$
		
		We remove the higher holomorphic terms.
		By Taylor expansion, we have
		$$ \int_C\bigl(|\phi(t,z)|-|\phi_0(z)+t\phi_1(z)|\bigr)\,dA_z=\operatorname{Re}\left(t^2\int_C\phi_2(z)\frac{\overline{\phi_0(z)}}{|\phi_0(z)|}\,dA_z\right)+o(|t|^2). $$
		The displayed $\operatorname{Re}(\cdot)$ term has zero circular integral. Thus
		$$
		\frac1{2\pi}\int_0^{2\pi}\int_C
		\bigl(|\phi(re^{i\theta},z)|-|\phi_0(z)+re^{i\theta}\phi_1(z)|\bigr)\,dA_z\,d\theta=o(r^2).
		$$
		
		For $a\ne0$ and $b\in\C$, we have
		$$ \lim_{r\to0^+}\frac1{2\pi r^2}\int_0^{2\pi}\bigl(|a+re^{i\theta}b|-|a|\bigr)\,d\theta=\frac{|b|^2}{4|a|}. $$
		Apply this pointwise with $a=\phi_0(z)$ and $b=\phi_1(z)$.
		\begin{itemize}
			\item If $\chi\in L^2$, dominated convergence applies.
			\item If $\chi\notin L^2$, Fatou's lemma gives an infinite lower limit.
		\end{itemize}
		In either case,
		$$ \lim_{r\downarrow0}\frac1{r^2}\left(\frac1{2\pi}\int_0^{2\pi}\int_C|\phi(re^{i\theta},z)|\,dA_z\,d\theta-\int_C|\phi_0(z)|\,dA_z\right)=\|\chi\|_2^2. $$
		
		Finally, as $r\to0$, $L^1$ convergence and boundedness of $\xi$ give
		$$ \frac1{2\pi}\int_0^{2\pi}\int_C|\xi(z)|^2|\phi(re^{i\theta},z)|\,dA_z\,d\theta\longrightarrow\int_C|\xi(z)|^2|\phi_0(z)|\,dA_z. $$
		Using the area density $|\phi(t,z)|(1-|t\xi(z)|^2)$ proves the second identity in \eqref{energy}.
	\end{proof}
	
	We now fix the base direction $v=[\xi]$ and vary the jet above it. In \eqref{energy} only $\chi$ varies.
	Set $\alpha=\widetilde\xi\mathbin{\lrcorner}\eta$.
	Away from the zeros and marks, write $\eta=\sqrt{\phi_0}\,dz$ locally on $Y$.
	Dividing the linearized holomorphicity condition for $q_t$ by $2\sqrt{\phi_0}$ gives the equivalence
	\begin{equation}\label{eq:compatible}
		\frac{\partial\phi_1}{\partial\bar z}
		=\xi\,\frac{\partial\phi_0}{\partial z}
		+2\phi_0\,\frac{\partial\xi}{\partial z}
		\quad\Longleftrightarrow\quad
		\bar\partial\chi=-\partial\alpha.
	\end{equation}
	Compare \cite[\S2.3, (2.3)]{MT06} for the variational formulation.

	By local triviality \cite[Theorem 4.4]{HK}, choose a holomorphic lift $q_t^{\mathrm{ref}}$ of $t\mapsto C_t$ through $q$ with first coefficient $\phi_1^{\mathrm{ref}}$.
	For any solution $\phi_1$ of \eqref{eq:compatible} with the prescribed poles, extend $$r=(\phi_1-\phi_1^{\mathrm{ref}})\,dz^2\in Q(C)$$ holomorphically to $r_t$ in the pullback bundle.
	Then $q_t^{\mathrm{ref}}+tr_t$ realizes $\phi_1$.

\medskip
	To find a smooth solution on $Y$, let $D$ be the reduced branch divisor of $\pi$ and write $$\pi_*\mathcal O_Y=\mathcal O_C\oplus L^{-1}$$, where $L^{\otimes 2}\simeq\mathcal O_C(D)$.
	Since $\alpha$ is anti-invariant and vanishes near the ramification points, it descends to $\alpha_C\in A^{0,1}(C,L^{-1})$.
	Let $D'_{L^{-1}}$ denote the $(1,0)$-part of the induced logarithmic connection.

	By \cite[Theorem 0.1]{Wan18}, or more generally \cite[Theorem B]{Zha26} with weight $1/2$ along each component of $D$, the equation
	$$\bar\partial\chi_C=-D'_{L^{-1}}\alpha_C$$ admits a solution $\chi_C\in A^{0,0}(C,\Omega_C^1(\log D)\otimes L^{-1})$.
	This lifts to a smooth anti-invariant solution $\chi_0$ of $$\bar\partial\chi_0=-\partial\alpha$$ on $Y$.\footnote{Indeed, in the local model $z=w^2$, let $e$ be the frame of $L^{-1}$ corresponding to $w$. Then $(dz/z)\otimes e$ lifts to $w\,dz/z=2\,dw$.}

	\needspace{5.5\baselineskip}
	Since $\chi_0+\alpha$ is closed, the Hodge decomposition gives
	$$ \chi_0=\beta_0+\partial u,\quad \alpha=\mathscr H\alpha+\bar\partial u, $$
	with $\beta_0$ holomorphic and $u$ anti-invariant. By orthogonality and Stokes's theorem,
	$$ \partial u\perp H^0(Y,K_Y),\quad \|\partial u\|_2^2=\|\bar\partial u\|_2^2=\|\alpha\|_2^2-\|\mathscr H\alpha\|_2^2. $$

	\begin{lemma}
		\label{lem:bochner-jets}
		Fix $(C,q)$ with $q\ne0$ and a tangent vector $v=[\xi]$ as above.
		\begin{enumerate}\alphitems
			\item There exists a jet $Z_{\min}$ above $v$ for which $\chi=\partial u$.
			\item For any jet $Z$ above $v$ with $\mathcal L_Z\A<+\infty$, we have $\chi=\partial u+\beta$, where $\beta$ is an anti-invariant holomorphic one-form on $Y$. Moreover,
			\begin{equation}\label{eq:bochner-area}
				\mathcal L_Z\A=-\A(q)\mathcal K_q(v)+\|\beta\|_2^2,\quad \partial_Z\A=\langle\beta,\eta\rangle_2.
			\end{equation}
		\end{enumerate}
	\end{lemma}
	\begin{proof}[Proof]
		(a)
		Since $\beta_0$ is holomorphic, $\partial u=\chi_0-\beta_0$ still solves $\bar\partial\chi=-\partial\alpha$.
		By \eqref{eq:compatible}, setting $\pi^*(\phi_1\,dz^2)=2\eta\,\partial u$ thus gives a solution $\phi_1$ away from the zeros and marks.
		Since $\xi$ vanishes near the zeros and marks, $\partial u$ is holomorphic near their preimages.
		At an odd-order point of $q$, of order $k\ge-1$, anti-invariance and $z=w^2$ give $\phi_1(z)=O(z^{(k-1)/2})$. For even orders we use unbranched coordinates.
		Thus $\phi_1\,d z^2$ is regular at unmarked zeros and has at most simple poles at the marks. The lift $q_t^{\mathrm{ref}}+tr_t$ constructed above therefore realizes $\phi_1$ and gives the desired jet $Z_{\min}$.
		
		(b)
		For every other jet $Z$ with finite $\mathcal L_Z\A$, put $\beta=\chi-\partial u$. By \eqref{eq:compatible}, $\beta$ is holomorphic away from the preimages of the zeros and marks.
		It is $L^2$ by \eqref{energy} and hence is an anti-invariant holomorphic one-form on $Y$.
		Orthogonality and \eqref{energy} give
		$$ \mathcal L_Z\A=\|\partial u+\beta\|_2^2-\|\widetilde\xi\mathbin{\lrcorner}\eta\|_2^2=-\|\mathscr H(\widetilde\xi\mathbin{\lrcorner}\eta)\|_2^2+\|\beta\|_2^2. $$
		As $\partial u$ is orthogonal to $\eta$, the first identity in \eqref{energy} also gives $\partial_Z\A=\langle\beta,\eta\rangle_2$.
	\end{proof}
	
	The term $\|\beta\|_2^2$ in \eqref{eq:bochner-area} measures the excess over the minimum. We record the resulting bounds for both $\A$ and $\log\A$.
	
	\begin{proposition}
		\label{jet}
		Let $q$ be a nonzero integrable quadratic differential on a smooth pointed curve $C$, and let $v\in T_C\mathcal T_{g,n}$.
		\begin{enumerate}\numitems
			\item The quantity $\mathcal K_q(v)$ defined in \eqref{eq:Kq(v)} satisfies
			\begin{equation}\label{eq:ineqK}
				\frac{|\langle v,q\rangle|^2}{\A(q)^2}\le\mathcal K_q(v)\le\|v\|_{\mathrm{Teich}}^2.
			\end{equation}
			\item Every holomorphic jet $Z$ above $v$ satisfies
			\begin{equation}\label{variation}
				\mathcal L_Z\A\ge-\A(q)\mathcal K_q(v)+\frac{|\partial_Z\A|^2}{\A(q)},\quad \mathcal L_Z\log\A\ge-\mathcal K_q(v).
			\end{equation}
			\item Among all jets above $v$, there is a unique jet $Z_{\min}\in T_{(C,q)}Q\mathcal T_{g,n}$ minimizing $\mathcal L_Z\A$, characterized by
			\begin{equation}\label{eq:chara_min_jet}
				\mathcal L_{Z_{\min}}\A=-\A(q)\mathcal K_q(v),\quad \partial_{Z_{\min}}\A=0.
			\end{equation}
		\end{enumerate}
	\end{proposition}
	\begin{proof}
		(1)
		The inequality $\frac{|\langle v,q\rangle|^2}{\A(q)^2}\le\mathcal K_q(v)$ in \eqref{eq:ineqK} follows from the Cauchy--Schwarz inequality. The inequality $\mathcal K_q(v)\le\|v\|_{\mathrm{Teich}}^2$ in \eqref{eq:ineqK} follows from the definition of the Teichm\"uller metric.
		
		(2)
		If $\mathcal L_Z\A=+\infty$, the inequalities follow from the logarithmic differentiation formula. Suppose now that $\mathcal L_Z\A$ is finite.
		Equation \eqref{eq:bochner-area} and Cauchy--Schwarz give the first inequality in \eqref{variation}.
		The logarithmic differentiation formula gives
		$$ \mathcal L_Z\log\A=-\mathcal K_q(v)+\frac{\|\beta\|_2^2}{\A(q)}-\frac{|\langle\beta,\eta\rangle_2|^2}{\A(q)^2}\ge-\mathcal K_q(v). $$
		
		(3)
		By \eqref{eq:bochner-area}, the minimum is attained exactly when $\beta=0$. This determines $\chi=\partial u$, hence $\phi_1$ and the jet $Z_{\min}$ uniquely.
	\end{proof}
	
	We next identify the minimizing jet in the norming direction $\mu_q$.
	The $\mathrm{SL}_2(\mathbb R)$-orbit of $(C,q)$ projects to a holomorphic Teichm\"uller disk in $\mathcal T_{g,n}$, but is not itself a holomorphic curve in $Q\mathcal T_{g,n}$.
	For the following corollary, let $\gamma(t)=(C_t,q_t)$ denote the standard holomorphic lift of this disk through $(C,q)$. Away from the zeros and poles of $q$, we have $q=(d\zeta)^2$ for some local coordinate $\zeta$ and we define
	\begin{equation}\label{eq:holoTeichflow}
		\gamma(0)=(C,q),\quad q_t=(d\zeta+t\,d\bar\zeta)^2,\quad t\in\mathbb D.
	\end{equation}
	The resulting family extends across the zeros using the local normal forms of quadratic differentials. See \cite[\S11.3]{FM}.
	At a simple pole, write $q=dz^2/z$. On the double cover $z=w^2$, the deformation descends by invariance under $w\mapsto-w$.
	
	\begin{corollary}
		\label{cor:norming-jet}
		Let $q\in Q(C)\setminus\{0\}$.
		\begin{enumerate}\alphitems
			\item The unique minimizing jet above $\mu_q$ is the first jet of $\gamma(t)$ generated by $q$ in \eqref{eq:holoTeichflow}. In particular,
			$$ \mathcal K_q(\mu_q)=1,\quad \mathcal L_{\gamma'(0)}\A=-\A(q),\quad \partial_{\gamma'(0)}\A=0. $$
			\item Suppose $(C_n,q_n)\to(C,q)$ with $q\ne0$, and let $v_n\in T_{C_n}\mathcal T_{g,n}$ satisfy
			$$ v_n\to\mu_q,\quad \|v_n\|_{\mathrm{Teich}}\le1. $$
			After taking a subsequence, the minimizing jets above $v_n$ at $(C_n,q_n)$ converge to $\gamma'(0)$.
		\end{enumerate}
	\end{corollary}
	
	\begin{proof}
		(a)
		The estimate \eqref{eq:ineqK} in Proposition \ref{jet}, together with $\langle\mu_q,q\rangle=\A(q)$, gives $\mathcal K_q(\mu_q)=1$. In flat coordinates, $q_t=(d\zeta+t\,d\bar\zeta)^2$, and hence
		$$ \A(\gamma(t))=(1-|t|^2)\A(q). $$
		Its first jet therefore attains the minimum in Proposition \ref{jet}.
		
		(b)
		For continuity, the estimate \eqref{eq:ineqK} gives
		$$ \frac{|\langle v_n,q_n\rangle|^2}{\A(q_n)^2}\le\mathcal K_{q_n}(v_n)\le1,\quad \mathcal K_{q_n}(v_n)\longrightarrow1. $$
		After a local $C^\infty$ trivialization of the family, choose continuously varying smooth representatives $\xi_n$ supported in a fixed compact set disjoint from neighborhoods of the limiting marks and zeros.
		For all sufficiently large $n$, these neighborhoods contain the marks and zeros of $q_n$.
		For the minimizing jets, \eqref{energy} and \eqref{eq:chara_min_jet} give
		$$ \|\chi_n\|_2^2=\|\widetilde\xi_n\mathbin{\lrcorner}\eta_n\|_2^2-\A(q_n)\mathcal K_{q_n}(v_n). $$
		The above estimate shows that $\|\chi_n\|_2$ is uniformly bounded. Thus the minimizing jets are bounded and, after passing to a subsequence, they converge.
		
		Now we prove that the limit jet is exactly $\gamma'(0)$. Fatou's lemma away from the limiting zeros gives, for every limiting jet,
		$$ \|\chi\|_2^2\le\|\widetilde\xi\mathbin{\lrcorner}\eta\|_2^2-\A(q). $$
		Equation \eqref{energy} and \eqref{eq:chara_min_jet} imply that this jet attains the minimum $-\A(q)$.
		By uniqueness, this jet is $\gamma'(0)$.
	\end{proof}
	
	In Appendix \ref{app:propagation} the base direction is prescribed on a boundary stratum. We will therefore need to lift the minimizing jet to a pullback bundle.
	
	\begin{corollary}
		\label{cor:pullback-jet}
		Let $W$ be a complex manifold, let $\varphi:W\to\mathcal T_{g,n}$ be holomorphic, and set $E_\varphi:=\varphi^*(\Omega^1_{\mathcal T_{g,n}})$.
		Write $\pi_\varphi:E_\varphi\to W$ for its projection and $\widetilde\varphi:E_\varphi\to Q\mathcal T_{g,n}$ for the natural map.
		\begin{itemize}
			\item For $(p,q)\in E_\varphi$ with $q\ne0$ and a prescribed $u\in T_pW$, let $Z_{\min}$ be the minimizing jet supplied by Proposition \ref{jet} above $v=d\varphi_p(u)$.
			There is a unique $Z\in T_{(p,q)}E_\varphi$ satisfying
			$$ d\pi_\varphi(Z)=u,\quad d\widetilde\varphi(Z)=Z_{\min}. $$
			\item If $(p_n,q_n,u_n)\to(p,q,u)$, $d\varphi_p(u)=\mu_q$, and $\|d\varphi_{p_n}(u_n)\|_{\mathrm{Teich}}\le1$, then the corresponding lifted minimizing jets converge to $Z$.
		\end{itemize}
	\end{corollary}
	
	\begin{proof}
		The tangent space of the pullback bundle is naturally
		$$ T_{(p,q)}E_\varphi=\left\{(u,w)\in T_pW\oplus T_{(\varphi(p),q)}Q\mathcal T_{g,n}:d\varphi_p(u)=d\pi_{g,n}(w)\right\}. $$
		Since $d\pi_{g,n}(Z_{\min})=d\varphi_p(u)$, the compatible pair $(u,Z_{\min})$ gives the required unique lift.
		The continuity assertion follows from Corollary \ref{cor:norming-jet}(b), since every subsequence has a further subsequence converging to the same lift $Z$.
	\end{proof}
	
	\subsection{From contractivity to Teichm\"uller disks}\label{subsec:contractive-disks}
	We return to Proposition \ref{disks}. The key point is that contractivity forces the projection to preserve the minimizing jet in the norming direction.
	
	For $q\in Q(C)\setminus \{0\}$, the diagonal matrices
	$$ \mathcal G_t:=\begin{pmatrix}e^t&0\\0&e^{-t}\end{pmatrix},\quad t\in\mathbb R, $$
	act on $(C,q)$ and define the \emph{real Teichm\"uller flow} on $Q\mathcal T_{g,n}$.
	We denote the orbit through $(C,q)$ by
	$$ O_q(t):=\mathcal G_t(C,q). $$
	Along this orbit, its real derivative vector field is
	\begin{align}\label{eq:realTeichmullerfield} \frac{d}{dt}O_q(t)\in \mathbb RT_{O_q(t)}\bigl(Q\mathcal T_{g,n}\bigr). \end{align}
	
	In the flat coordinate of \eqref{eq:holoTeichflow}, the differential along the real orbit is $\cosh^2(t)(d\zeta+\tanh(t)\,d\bar\zeta)^2$. Thus the real orbit and the standard holomorphic lift restricted to the real axis have the same derivative at zero.
	
	\begin{proof}[Proof of Proposition \ref{disks}]
		Work on a marked embedded branch of $U$ and identify $\Omega^1_U$ with $\mathcal Q_s:=s(\Omega^1_U)\subset Q\mathcal T_{g,n}$ via $s$.
		
		\stepcounter{stepseries}
		\begin{step}
			Norming differentials and tangent directions.
		\end{step}
		For every $v\in T_CU$ with $\|v\|_{\mathrm{Teich}}=1$, there is a unique quadratic differential $q(v)\in Q(C)$ satisfying $\A(q(v))=1$ and $\langle v,q(v)\rangle=1$ \cite[Lemmata 2.1 \& 2.4]{BDR}. We prove that $q(v)\in \mathcal Q_s$. Indeed, $P^\vee v=v$ and contractivity $R=1$ give
		$$ 1=\langle v,Pq(v)\rangle\le\A(Pq(v))\le\A(q(v))=1, $$
		so uniqueness of the unit norming differential implies $Pq(v)=q(v)$.
		It therefore suffices to prove that the Teichm\"uller disk generated by every nonzero $q\in\mathcal Q_s$ lies in $N$.
		
		For $(C,q)\in\mathcal Q_s$ with $q\ne0$ and $k\in\ker\KS$, $R= 1$ gives $\A(q)\le\A(q+k)$.
		Differentiation along $k$ and $ik$ gives $\langle\mu_q,k\rangle=0$, so $\mu_q\in T_CU$.
		
		\begin{step}
			Tangency of the real Teichm\"uller flow.
		\end{step}
		Under the projection $\mathbb RT\bigl(Q\mathcal T_{g,n}\bigr)\to\mathbb RT(\mathcal T_{g,n})$, the image of $\left.\frac{d}{dt}\right|_{t=0}O_q(t)$ is $\mu_q+\overline{\mu_q}$. Consequently there is a local holomorphic curve $\gamma(z)$ in $Q\mathcal T_{g,n}|_U$, with
		\begin{align}\label{eq:gammaprime} \gamma(0)=q,\quad (\gamma'(0))_{\mathbb R}=\left.\frac{d}{dt}\right|_{t=0}O_q(t), \end{align}
		where for any $v\in T\bigl(Q\mathcal T_{g,n}\bigr)$, the associated real vector $(v)_{\mathbb R}:=v+\overline v\in \mathbb RT\bigl(Q\mathcal T_{g,n}\bigr)$.
		
		The areas of $P\gamma(z)$ and $\gamma(z)$ agree at zero, and $\A(P\gamma(z))\le\A(\gamma(z))$.
		Thus
		$$ \mathcal L_{(P\gamma)'(0)}\A\le \mathcal L_{\gamma'(0)}\A.
		$$
		By \eqref{eq:gammaprime}, the holomorphic first jet $\gamma'(0)$ agrees with the holomorphic first jet of the standard lift of the Teichm\"uller disk through $(C,q)$.
		Corollary \ref{cor:norming-jet}(a) gives $\mathcal L_{\gamma'(0)}\A=-\A(q)$ and $\mathcal K_q(\mu_q)=1$. Hence the inequality \eqref{variation} gives
		$$ \mathcal L_{(P\gamma)'(0)}\A\ge-\A(q). $$
		Thus $\mathcal L_{(P\gamma)'(0)}\A=\mathcal L_{\gamma'(0)}\A=-\A(q)$ and both jets minimize $\mathcal L_{\bullet}\A$. The uniqueness assertion in Proposition \ref{jet} gives
		$$ (P\gamma)'(0)=\gamma'(0)\in T_q\mathcal Q_s. $$
		By \eqref{eq:gammaprime}, we obtain
		\begin{align}\label{eq:flow} \left.\frac{d}{dt}\right|_{t=0}O_q(t)=(\gamma'(0))_{\mathbb R}\in\mathbb RT_q\mathcal Q_s. \end{align}
		
		\begin{step}\label{step:local-invariance}
			Local invariance on a dense open set.
		\end{step}
		Let $\mathcal Q_s^\circ\subset\mathcal Q_s\setminus0$ be a dense open subset on which the zero type and square type are locally constant.
		Locally, $\mathcal Q_s^\circ$ is a smooth submanifold of the corresponding quadratic stratum.
		For squares we use the Abelian period coordinates of a local square root ($k=1$), here and in Appendix \ref{app:propagation}. Its sign does not affect the induced flow.
		By \eqref{eq:flow} and \cite[Corollary 2.3]{BCGGM}, for any $q\in \mathcal Q_s^\circ$, the vector field $q\mapsto\left.\frac{d}{dt}\right|_{t=0}O_q(t)$ is well-defined and smooth on $\mathcal Q_s^\circ$. By the uniqueness of integral curves, we have for any $q\in\mathcal Q_s^\circ$ and sufficiently small real $t$
		$$ O_q(t)\in\mathcal Q_s^\circ. $$
		Dividing by $\cosh^2(t)$ shows that the lift in \eqref{eq:holoTeichflow} lies in $\mathcal Q_s$ for small real parameters. The identity theorem gives the same conclusion for small complex parameters.
		By openness, for any $q\in\mathcal Q_s^\circ$ and sufficiently small $z\in\mathbb D$, the standard holomorphic lift of the Teichm\"uller disk generated by $q$ at parameter $z$ lies in $\mathcal Q_s^\circ$.
		
		\begin{step}
			Passage to arbitrary differentials.
		\end{step}
		For any $q\ne0$ in $\mathcal Q_s$, let $d_q:\mathbb D\to\mathcal T_{g,n}$ be the complex Teichm\"uller disk defined by $q$. We prove that there is $0<\delta\le1$ such that $d_q(\mathbb D_{\delta})$ has image in $U$, where $\mathbb D_{\delta}=\{z\in\mathbb D:|z|<\delta\}$. Approximate $q$ by a sequence $q_n$ of $\mathcal Q_s^\circ$.
		
		To choose a common radius, take a neighborhood $V$ of $C$ in which the specified branch is closed analytic. Choose $0<\delta<1$ with $d_q(\overline{\mathbb D}_\delta)\subset V$. By the uniform convergence \cite[Lemma 2.3]{BDR} (after normalizing $q_n$ and $q$ to unit area), we have $d_{q_n}(\mathbb D_\delta)\subset V$ for all sufficiently large $n$.
		
		By Step \ref{step:local-invariance}, each $d_{q_n}$ lies in the specified branch near zero. The identity theorem applied to its local defining equations gives $d_{q_n}(\mathbb D_\delta)\subset U$. Passing to the limit gives $d_q(\mathbb D_\delta)\subset U$.
		Since $N$ is closed analytic, the complex Teichm\"uller disk defined by any nonzero $q\in \mathcal Q_s$ lies completely in $N$.
	\end{proof}
    
	\section{Reduction to a noncontracted boundary divisor}\label{sec:boundary}

	In this section, we show that if $R>1$, then the node projection attains $R$ along a noncontracted boundary divisor. By Proposition \ref{prop:limblock}, $1\le R<\infty$, and Proposition \ref{disks} settles the case $R=1$.

	We first locate a collar block of norm $R$.
	\begin{lemma}
	\label{lem:propagation}
		Suppose $R>1$.
		\begin{enumerate}\numitems
			\item No smooth fiber $C_p$ has $\|P_p\|_1=R$.
			\item If the block $\Pbd$ defined in \eqref{eq:projection-blocks} on an open boundary stratum $S^\circ$ has $\|\Pbd\|_{\mathrm{bd}}=R$, then at some point $p_0\in S\setminus S^\circ$, the block $\Pnodlim$ defined in Proposition \ref{prop:limblock} has $\|\Pnodlim\|_{\ell^1}=R$.
		\end{enumerate}
	\end{lemma}

	The proof of Lemma \ref{lem:propagation} is given in Appendix \ref{app:propagation}.

	To distinguish the contributions of divisors meeting at a point, we weight each node by the vanishing order of its plumbing parameter along the divisor in question.

	Let $\boldsymbol{\mathrm w}=(w_i)$ be a nonzero nonnegative real vector, put $|\boldsymbol{\mathrm a}|_{\boldsymbol{\mathrm w}}:=\sum_iw_i|a_i|$, and write $\Pnod=(p_{ij})_{i,j\in I}$.
	If $p_{ij}=0$ whenever $w_i>0$ and $w_j=0$, define
	\begin{equation}\label{eq:weighted-columns}
		\|\Pnod\|_{\boldsymbol{\mathrm w}}:=\max_{j:w_j>0}\frac{\sum_iw_i|p_{ij}|}{w_j}.
	\end{equation}
	Otherwise, set $\|\Pnod\|_{\boldsymbol{\mathrm w}}=+\infty$.
	Whenever this norm is finite, the triangle inequality gives
	$$
		|\Pnod\boldsymbol{\mathrm a}|_{\boldsymbol{\mathrm w}}\le\|\Pnod\|_{\boldsymbol{\mathrm w}}|\boldsymbol{\mathrm a}|_{\boldsymbol{\mathrm w}}\quad\text{for every }\boldsymbol{\mathrm a}.
	$$
	Equality holds for $\boldsymbol{\mathrm a}=e_j/w_j$, where $e_j$ is the $j$th standard basis vector and $j$ realizes the maximum in \eqref{eq:weighted-columns}.

	To see how this norm arises, consider a point on just one boundary divisor.
	Fix $\alpha$ and $p_0\in D_\alpha^\circ$, and let $p_n\to p_0$ be the sequence in Proposition \ref{prop:limblock}.
	Let $I$ index the persistent nodes and put $\boldsymbol{\mathrm m}_\alpha=(m_{i\alpha})_{i\in I}$, with $m_{i\alpha}>0$.
	By \eqref{orders},
	$$
		\log\frac1{|t_i(p_n)|}=m_{i\alpha}\log\frac1{|z_\alpha(p_n)|}+O(1),\quad i\in I.
	$$
	Thus \eqref{eq:rescaled-blocks} gives
	$$
		\Pnodlim=\operatorname{diag}(m_{i\alpha})\Pnod(p_0)\operatorname{diag}(m_{i\alpha})^{-1}.
	$$
	The $\ell^1$ column-sum formula and \eqref{eq:weighted-columns} therefore yield
	\begin{equation}\label{eq:weighted-versus-collar}
		\|\Pnodlim\|_{\ell^1}=\max_{j\in I}\frac{\sum_{i\in I}m_{i\alpha}|p_{ij}(p_0)|}{m_{j\alpha}}=\|\Pnod(p_0)\|_{\boldsymbol{\mathrm m}_\alpha}.
	\end{equation}

	The next lemma singles out a divisor on which \eqref{eq:weighted-versus-collar} attains $R$.

	\begin{lemma}
	\label{lem:reduction}
		If a collar block satisfies $\|\Pnodlim\|_{\ell^1}=R$, then there exists a boundary divisor $D_\alpha$ of $B$ with the following properties.
		\begin{enumerate}\alphitems
			\item At a general point of $D_\alpha$, the induced node projection $\Pnod$ has $\|\Pnod\|_{\boldsymbol{\mathrm m}_\alpha}=R$, where $\boldsymbol{\mathrm m}_\alpha$ is its vector of node vanishing orders defined in \eqref{orders}.
			\item For the map $j:D_\alpha\to\prod_A\overline{\M}_{g_A,n_A}$ in \eqref{eq:boundary-family-map}, $dj$ has generic rank $\dim B-1$.
		\end{enumerate}
	\end{lemma}

	Before proving Lemma \ref{lem:reduction}, we explain why the rank condition in (b) forces the node projection to have rank one.

	Let $D_\alpha$ be a boundary divisor on which $dj$ has rank $\dim B-1$ generically.
	Fix a general point $p_0\in D_\alpha^\circ$, and let $z_\alpha$ be a local defining coordinate for $D_\alpha$.
	By \eqref{orders}
	\begin{equation}\label{eq:transverse-node-orders}
		t_i=u_iz_\alpha^{m_{i\alpha}},\quad u_i(p_0)\ne0,\quad m_{i\alpha}>0,\quad i\in I,
	\end{equation}
	where $I$ indexes the persistent nodes.
	Write $\mathcal F:=\mathcal F_{D_\alpha}$ for their Euler subbundle.

	Since $dj_{p_0}$ has rank $\dim B-1$ and is injective on $T_{p_0}D_\alpha$, the quotient compatibility \eqref{eq:quotient-compatibility} consequently gives
	$$
		d\iota_{\log,p_0}(u)\in\mathcal F_{p_0}\quad\Longleftrightarrow\quad dj_{p_0}(\rho_{D_\alpha}(u))=0\quad\Longleftrightarrow\quad u\in\ker\rho_{D_\alpha}.
	$$
	By \eqref{eq:source-quotient}, this kernel is the logarithmic Euler line $\C\left(z_\alpha\frac{\partial}{\partial z_\alpha}\right)_{p_0}$, and \eqref{eq:transverse-node-orders} gives
	$$
		d\iota_{\log,p_0}\left(\left(z_\alpha\frac{\partial}{\partial z_\alpha}\right)_{p_0}\right)=\sum_{i\in I}m_{i\alpha}\epsilon_i,\quad \mathcal F_{p_0}\cap\im d\iota_{\log,p_0}=\C\boldsymbol{\mathrm m}_\alpha.
	$$

	By \S\ref{subsec:blocks}, $P^\vee$ projects onto $\im d\iota_{\log}$, and Lemma \ref{pres} shows that it preserves $\mathcal F$.
	Thus
	$$
		\im\bigl(P^\vee_{p_0}|_{\mathcal F_{p_0}}\bigr)=\mathcal F_{p_0}\cap\im d\iota_{\log,p_0}=\C\boldsymbol{\mathrm m}_\alpha.
	$$
	Hence its matrix is $\boldsymbol{\mathrm m}_\alpha\boldsymbol\gamma^T$, where both $\boldsymbol{\mathrm m}_\alpha$ and $\boldsymbol\gamma=(\gamma_i)_{i\in I}$ are column vectors.
	By $(P^\vee)^2=P^\vee$, we have
	$$
		\boldsymbol\gamma^T\boldsymbol{\mathrm m}_\alpha=\sum_{i\in I}m_{i\alpha}\gamma_i=1.
	$$
	By \eqref{eq:target-quotient}, the dual of $E_{p_0}/(E_{\mathrm{bd},D_\alpha})_{p_0}$ is $\mathcal F_{p_0}$, so the induced node projection is the transpose of $P^\vee_{p_0}|_{\mathcal F_{p_0}}$.
	Consequently,
	\begin{equation}\label{eq:rank-one-node-projection}
		\Pnod=\boldsymbol\gamma\boldsymbol{\mathrm m}_\alpha^T,\quad \Pnod\boldsymbol{\mathrm a}=\boldsymbol\gamma\sum_{i\in I}m_{i\alpha} a_i.
	\end{equation}
	Under the conclusion of Lemma \ref{lem:reduction}, the weighted column formula \eqref{eq:weighted-columns} now gives
	\begin{equation}\label{eq:rank-one-node-norm}
		\|\Pnod\|_{\boldsymbol{\mathrm m}_\alpha}=\max_{j\in I}\frac{\sum_{i\in I}m_{i\alpha}|\gamma_i m_{j\alpha}|}{m_{j\alpha}}=\sum_{i\in I}m_{i\alpha}|\gamma_i|=R.
	\end{equation}

	\begin{proof}[Proof of Lemma \ref{lem:reduction}]
		We first compare the collar norm with the weighted norms of the divisors through the limiting point. Some of these divisors may be contracted. We then use the Stein factorization to find a noncontracted divisor attaining $R$.
		\stepcounter{stepseries}
		\begin{step}
			Replace logarithmic rates by divisor weights.
		\end{step}
		At the limiting point $p$ of $p_n$ in Proposition \ref{prop:limblock}, let $J$ index the boundary divisors through $p$.
		Write $\Pnod(p)=(p_{ij}(p))$ and put $\boldsymbol{\mathrm m}_\alpha=(m_{i\alpha})_i$.
		By \eqref{orders},
		$$
			\left(\log\frac1{|t_i|}\right)_i=\sum_\alpha\log\frac1{|z_\alpha|}\,\boldsymbol{\mathrm m}_\alpha+O(1).
		$$

		For a fixed input column $j$, the proof of Proposition \ref{prop:limblock} gives $|p_{ij}(p_n)|\le C|z_\alpha(p_n)|$ whenever $m_{i\alpha}>0$ and $m_{j\alpha}=0$.
		Consequently, we have
		$$\sum_{\alpha:m_{j\alpha}=0}\log\frac1{|z_\alpha(p_n)|}\sum_i m_{i\alpha}|p_{ij}(p_n)|\le C\sum_{\alpha:m_{j\alpha}=0}|z_\alpha(p_n)|\log\frac1{|z_\alpha(p_n)|}
			\longrightarrow0.
		$$

		The remaining terms form a weighted average.
		Since $\log(1/|t_j(p_n)|)\to\infty$, equation \eqref{orders} therefore gives for any $j\in I$
		\begin{align*}
			\sum_i\frac{\log(1/|t_i(p_n)|)}{\log(1/|t_j(p_n)|)}|p_{ij}(p_n)|&=
			\frac{\displaystyle\sum_{\alpha:m_{j\alpha}>0}
				m_{j\alpha}\log\frac1{|z_\alpha(p_n)|}
				\left(\frac{\sum_i m_{i\alpha}|p_{ij}(p_n)|}{m_{j\alpha}}\right)}
			{\displaystyle\sum_{\alpha:m_{j\alpha}>0}
				m_{j\alpha}\log\frac1{|z_\alpha(p_n)|}}
			+o(1)\\
			&\le
			\max_{\alpha:m_{j\alpha}>0}
			\frac{\sum_i m_{i\alpha}|p_{ij}(p_n)|}{m_{j\alpha}}
			+o(1).
		\end{align*}
		Taking limits and applying \eqref{eq:weighted-columns}, we obtain
		\begin{equation}\label{eq:first-divisor-bound}
			\|\Pnodlim\|_{\ell^1}\le\max_\alpha\|\Pnod(p)\|_{\boldsymbol{\mathrm m}_\alpha}.
		\end{equation}

		\begin{step}
			Descend the projection and compare divisor weights.
		\end{step}
		We now express the weights in \eqref{eq:first-divisor-bound} as nonnegative combinations of weights of noncontracted divisors.
		Choose an \'etale chart $T\to\overline{\M}_{g,n}$ around $\iota(p)$ and shrink it so that its boundary is
		$$
			\Delta_T=\left\{\prod_{i\in I}t_i=0\right\},
		$$
		where $t_i$ is the smoothing parameter of the $i$th labeled node.
		Let $B_{\mathrm{loc}}$ be the connected component of $B\times_{\overline{\M}_{g,n}}T$ containing a chosen lift of $p$, still denoted by $p$.
		The induced proper morphism $B_{\mathrm{loc}}\to T$, generically finite onto its image, admits a Stein factorization
		$$
			B_{\mathrm{loc}}\xrightarrow{\pi}Y\xrightarrow{h}T
		$$
		compatible with \'etale base change \cite[Tags 03GY \& 03H0]{Stacks}.
		We use the following properties of this factorization.
		\begin{itemize}
			\item $Y$ is normal, $h$ is finite, $\pi$ is proper birational, and $\pi_*\mathcal O_{B_{\mathrm{loc}}}=\mathcal O_Y$.
			\item $\pi$ is an isomorphism near the generic points of divisors of $Y$ \cite[Tag 0BFP]{Stacks}.
		\end{itemize}

		Put $E_Y:=h^*\Omega_T^1(\log\Delta_T)$.
		Since $E|_{B_{\mathrm{loc}}}=\pi^*E_Y$, the projection formula gives a unique endomorphism $P_Y$ such that $P|_{B_{\mathrm{loc}}}=\pi^*P_Y$.

		Put $D_Y:=(h^{-1}\Delta_T)_{\mathrm{red}}$, and let $D_{Y,\lambda}$ be its irreducible components passing through $y=\pi(p)$.
		Define
		$$
			\boldsymbol{\mathrm w}_\lambda:=\bigl(\operatorname{ord}_{D_{Y,\lambda}}(h^*t_i)\bigr)_{i\in I}.
		$$
		For every divisor $D_\alpha$ through $p$, we claim that there exist real numbers $r_{\alpha\lambda}\ge0$ such that
		\begin{align}\label{eq:cone}
			\boldsymbol{\mathrm m}_\alpha=\sum_\lambda r_{\alpha\lambda}\boldsymbol{\mathrm w}_\lambda,\quad\text{equivalently}\quad m_{i\alpha}=\sum_\lambda r_{\alpha\lambda}w_{\lambda,i}\quad(i\in I).
		\end{align}

		Indeed, suppose that $\boldsymbol{\mathrm n}=(n_i)_{i\in I}\in\Z^I$ satisfies $\langle\boldsymbol{\mathrm n},\boldsymbol{\mathrm w}_\lambda\rangle\ge0$ for every $\lambda$.
		The rational monomial $\prod_{i\in I}(h^*t_i)^{n_i}$ has no pole along any irreducible divisor of $Y$ passing through $y$.
		By normality, it is therefore regular in a neighborhood of $y$ \cite[Tag 0AVB]{Stacks}. So its pullback satisfies
		$$
			\langle\boldsymbol{\mathrm n},\boldsymbol{\mathrm m}_\alpha\rangle=\operatorname{ord}_{D_\alpha}\left(\prod_{i\in I}(\pi^*h^*t_i)^{n_i}\right)\ge0.
		$$
		This proves \eqref{eq:cone} by duality.

		\begin{step}
			Select a divisor attaining $R$.
		\end{step}
		Let $\widetilde D_{Y,\lambda}$ be the strict transform of $D_{Y,\lambda}$, obtained by closing its inverse image over the locus where $\pi$ is an isomorphism.
		Since $\pi$ is an isomorphism near the generic point of $D_{Y,\lambda}$, the node vanishing orders along $\widetilde D_{Y,\lambda}$ are $\boldsymbol{\mathrm w}_\lambda$ \cite[Tag 0BFP]{Stacks}.
		Put $I_\lambda:=\{i\in I:w_{\lambda,i}>0\}$, which indexes its persistent nodes.

		At a general point $\widetilde p_\lambda$, \eqref{eq:divisor-blocks} gives $p_{ij}(\widetilde p_\lambda)=0$ for $i\in I_\lambda$ and $j\notin I_\lambda$.
		For $x\in\widetilde D_{Y,\lambda}$, put
		$$
			c_\lambda(x):=\max_{j\in I_\lambda}\frac{\sum_{i\in I_\lambda}w_{\lambda,i}|p_{ij}(x)|}{w_{\lambda,j}}.
		$$
		By \eqref{eq:divisor-blocks}, this is the corresponding weighted node norm.
		Equation \eqref{eq:weighted-versus-collar} and Proposition \ref{prop:limblock} give $c_\lambda(x)\le R$ at general points, hence everywhere by continuity.

		We compare the projections at points of the same fiber of $\pi$.
		Since $\widetilde D_{Y,\lambda}\to D_{Y,\lambda}$ is proper and surjective, choose $\widetilde p_\lambda'\in\widetilde D_{Y,\lambda}\cap\pi^{-1}(y)$.
		Using $P=\pi^*P_Y$, we obtain
		$$
			|\Pnod(p)\boldsymbol{\mathrm a}|_{\boldsymbol{\mathrm w}_\lambda}=|\Pnod(\widetilde p_\lambda')\boldsymbol{\mathrm a}|_{\boldsymbol{\mathrm w}_\lambda}\le R|\boldsymbol{\mathrm a}|_{\boldsymbol{\mathrm w}_\lambda}\quad(\boldsymbol{\mathrm a}\in\C^I).
		$$
		By \eqref{eq:first-divisor-bound} and \eqref{eq:cone},
		$$
			R=\|\Pnodlim\|_{\ell^1}\le\max_{\alpha\in J}\|\Pnod(p)\|_{\boldsymbol{\mathrm m}_\alpha}\le\max_\lambda\|\Pnod(p)\|_{\boldsymbol{\mathrm w}_\lambda}\le R.
		$$

		Choose $\lambda$ with $\|\Pnod(p)\|_{\boldsymbol{\mathrm w}_\lambda}=R$.
		Descent then gives $c_\lambda(\widetilde p_\lambda')=R$.
		By definition $c_\lambda$ is plurisubharmonic on $\widetilde D_{Y,\lambda}$.
		The maximum principle therefore gives $c_\lambda\equiv R$.

		Let $D_\alpha\subset B$ be the closure of the image of this $\widetilde D_{Y,\lambda}$.
		The \'etale pullback identifies node orders and weighted norms, so $\|\Pnod\|_{\boldsymbol{\mathrm m}_\alpha}=R$ at a general point of $D_\alpha$.
		Finally, finiteness of $h|_{D_{Y,\lambda}}$ and the generic local isomorphism property of $\pi$ show that $dj$ has generic rank $\dim B-1$.
	\end{proof}

	Thus, if $R>1$, Lemmata \ref{lem:propagation} and \ref{lem:reduction} give a single divisor on which the rank-one projection \eqref{eq:rank-one-node-projection} has weighted norm $R$.

	\section{Proofs of the main theorems}\label{sec:norm}

	In this section, we complete the proof of Theorem \ref{criterion}. 
	We then apply Theorem \ref{criterion} to the WP orthogonal splitting to prove Theorem \ref{thm:wp}.

	\subsection{Proof of Theorem \ref{criterion}}\label{sec:proofthmA}

	\begin{proof}[Proof of (ii) $\Rightarrow$ (i) of Theorem \ref{criterion}]
		If $D=\varnothing$, compactness of $U=B$ implies that $R$ is attained at an interior point.
		The interior maximum argument in Lemma \ref{lem:propagation} therefore gives $R=1$, and Proposition \ref{disks} proves (i) without recourse to the boundary argument or Lemma \ref{lem:reduction}.

		We may thus assume that $D\ne\varnothing$ and suppose, by contradiction, that $R>1$.
		Use the divisor $D_\alpha=\{z_\alpha=0\}$ and the point $p_0\in D_\alpha$ constructed in Lemma \ref{lem:reduction}.
		The rank-one formula \eqref{eq:rank-one-node-projection} will allow us to cancel the leading logarithmic terms in $\A(Pq)-R\A(q)$.
		We will choose $q$ so that the remaining finite part is strictly positive.

		\stepcounter{stepseries}
		\begin{step}\label{step:finite-parts}
			The augmented finite-part comparison.
		\end{step}
		We use $z_\alpha$ as the transverse parameter and write $t_i=u_iz_\alpha^{m_{i\alpha}}$ as in \eqref{eq:transverse-node-orders}.
		For $q_0\in Q(C_{p_0})$, put
		$$
			\operatorname{FP}_{\mathrm{aug}}(q_0):=\operatorname{FP}(q_0)-2\pi\sum_{i\in I}|a_i(q_0)|\log|u_i(p_0)|.
		$$

		By the Jenkins--Strebel theorem \cite[Theorems 33 \& 36]{AC}, there exists $q_0\in Q(C_{p_0})$ with $a_i(q_0)=|\gamma_i|$ for every $i\in I$. On each normalized component $C_A$ there are two cases.
		\begin{itemize}
			\item If some incident coefficient is positive, the restriction is a Jenkins--Strebel differential up to sign.
			\item If all incident coefficients vanish, the restriction is zero.
		\end{itemize}

		By \eqref{eq:rank-one-node-projection} and \eqref{eq:rank-one-node-norm}, the $i$-th node coefficient of $Pq_0$ is $R\gamma_i$.
		Thus $|Pq_0|-R|q_0|$ is integrable on the normalization of $C_{p_0}$.

		By \cite[Theorem 33(ii)]{AC}, each normalized component $C_A$ on which $q_0\not\equiv0$ is the union of disjoint Strebel disks and a set of area zero. Each Strebel disk contains one pole with $|\gamma_i|>0$. On each such disk, write
		$$
			q_0=|\gamma_i|(d\zeta/\zeta)^2,\quad Pq_0=\psi_i(\zeta)(d\zeta/\zeta)^2.
		$$
		Then $a_i(Pq_0)=\psi_i(0)=R\gamma_i$ by \eqref{eq:rank-one-node-projection}. Together with \eqref{eq:FP_normal} this gives
		\begin{align}\label{eq:FPaugterms}
			\operatorname{FP}_{\mathrm{aug}}(Pq_0)-R\operatorname{FP}_{\mathrm{aug}}(q_0)=\int_{\widetilde C_{p_0}}\bigl(|Pq_0|-R|q_0|\bigr).
		\end{align}

		We estimate the integral in \eqref{eq:FPaugterms} on each Strebel disk separately.
		Normalize each Strebel disk to $\{|\zeta|<1\}$.
		Since $\psi_i$ is holomorphic, the mean-value formula and the triangle inequality give, for $0<r<1$,
		$$
			\frac1{2\pi}\int_0^{2\pi}|\psi_i(re^{i\theta})|\,d\theta\ge\left|\frac1{2\pi}\int_0^{2\pi}\psi_i(re^{i\theta})\,d\theta\right|=|\psi_i(0)|=R|\gamma_i|.
		$$
		Consequently,
		$$
			\int_{\{0<|\zeta|<1\}}\bigl(|Pq_0|-R|q_0|\bigr)=\int_0^1\left(\int_0^{2\pi}|\psi_i(re^{i\theta})|\,d\theta-2\pi R|\gamma_i|\right)\frac{dr}{r}\ge0.
		$$
		The Strebel disks cover every component on which $q_0\not\equiv0$ up to a set of area zero.
		On the remaining components, the integrand is $|Pq_0|\ge0$.
		Hence the integral in \eqref{eq:FPaugterms} is nonnegative.

		When every node coefficient is nonzero, the inequality is strict.
		If every $|\gamma_i|>0$ and \eqref{eq:FPaugterms} is zero, then $Pq_0/q_0$ is a constant on each normalized component.
		Connectedness and matching nonzero node coefficients give $Pq_0=\lambda q_0$ with $\lambda\in\mathbb C$ and $|\lambda|=R$.
		Since $P^2=P$ and $Pq_0\ne0$, we have $\lambda=1$, contradicting $R>1$.
		Thus \eqref{eq:FPaugterms} is positive in this case.

		\begin{step}
			Zero node coefficients.
		\end{step}
		Suppose that at least one node coefficient of $q_0$ vanishes.
		By connectedness, choose a node $i$ with $\gamma_i=0$ incident to a component on which $q_0\not\equiv0$.
		By \eqref{eq:frame}, $a_k(\sigma_i(p_0))=\delta_{ki}$ for every $k\in I$.
		For any $\varepsilon>0$, put $q_{0,\varepsilon}:=q_0+\varepsilon\sigma_i(p_0).$

		As $\varepsilon\to0^+$, we give the following two asymptotic formulas.
		\begin{enumerate}\alphitems
			\item $\operatorname{FP}_{\mathrm{aug}}(Pq_{0,\varepsilon})=\operatorname{FP}_{\mathrm{aug}}(Pq_0)+O(\varepsilon)$.
			\item $\displaystyle\frac{\operatorname{FP}_{\mathrm{aug}}(q_{0,\varepsilon})-\operatorname{FP}_{\mathrm{aug}}(q_0)}{\varepsilon}\longrightarrow-\infty$.
		\end{enumerate}

		To prove (a), note that $P\sigma_i(p_0)-(m_{i\alpha}/R)Pq_0$ has zero node coefficients. Hence the triangle inequality gives
		$$\left|\operatorname{FP}_{\mathrm{aug}}(Pq_{0,\varepsilon})
					-\left(1+\frac{\varepsilon m_{i\alpha}}{R}\right)\operatorname{FP}_{\mathrm{aug}}(Pq_0)\right|\le\varepsilon\Abd\left(P\sigma_i(p_0)-\frac{m_{i\alpha}}{R}Pq_0\right).
		$$

		For (b), recall that the node-coefficient supports of $q_0$ and $\sigma_i(p_0)$ are disjoint, so
		$$
			\operatorname{FP}_{\mathrm{aug}}(q_0)+\varepsilon\operatorname{FP}_{\mathrm{aug}}(\sigma_i(p_0))
					-\operatorname{FP}_{\mathrm{aug}}(q_{0,\varepsilon})=\int_{\widetilde C_{p_0}}\bigl(|q_0|+\varepsilon|\sigma_i(p_0)|
					-|q_0+\varepsilon\sigma_i(p_0)|\bigr).
		$$
		This integral is nonnegative and bounded by $2\int_{\widetilde C_{p_0}}\min(|q_0|,\varepsilon|\sigma_i(p_0)|)$.
		When $q_0\ne0$, as $\varepsilon\to0$, we have
		$$
		\frac{\mathcal D_\varepsilon}{\varepsilon}:=\frac{|q_0|+\varepsilon|\sigma_i(p_0)|-|q_0+\varepsilon\sigma_i(p_0)|}{\varepsilon}\longrightarrow |\sigma_i(p_0)|-\operatorname{Re}\left(\frac{\sigma_i(p_0)\overline{q_0}}{|q_0|}\right)=:\mathcal D_0.
		$$

		At the chosen branch of node $i$, write $\zeta=re^{i\theta}$ and
		$$
			q_0=\zeta^\ell h(\zeta)(d\zeta/\zeta)^2,\quad \sigma_i(p_0)=(1+O(\zeta))(d\zeta/\zeta)^2,\quad \ell\ge1,\quad h(0)\ne0.
		$$
		The local expansions above imply
		$$
			\mathcal D_0=\left[1-\operatorname{Re}\left(e^{-i\ell\theta}\frac{\overline{h(0)}}{|h(0)|}\right)+O(r)\right]\frac{dr\,d\theta}{r},
		$$
		where the error is uniform in $\theta$.
		Since $\ell\ge1$, for sufficiently small $\delta>0$ we obtain
		$$
			\int_{\{0<|\zeta|<\delta\}}\mathcal D_0=2\pi\int_0^\delta(1+O(r))\frac{dr}{r}\ge\pi\int_0^\delta\frac{dr}{r}=+\infty.
		$$

		Fatou's lemma therefore gives
		$$
	\frac{\operatorname{FP}_{\mathrm{aug}}(q_{0,\varepsilon})-\operatorname{FP}_{\mathrm{aug}}(q_0)}{\varepsilon}=\operatorname{FP}_{\mathrm{aug}}(\sigma_i(p_0))-\frac1\varepsilon\int_{\widetilde C_{p_0}}\mathcal D_\varepsilon\longrightarrow-\infty.
		$$
		Combining (a) and (b) with Step \ref{step:finite-parts} gives, for all sufficiently small $\varepsilon>0$,
		$$
			\operatorname{FP}_{\mathrm{aug}}(Pq_{0,\varepsilon})>R\operatorname{FP}_{\mathrm{aug}}(q_{0,\varepsilon}).
		$$

		\begin{step}
			Return to a smooth fiber.
		\end{step}
		Replace $q_0$ by $q_{0,\varepsilon}$ when necessary.
		In both cases its node coefficients are nonnegative and $\operatorname{FP}_{\mathrm{aug}}(Pq_0)>R\operatorname{FP}_{\mathrm{aug}}(q_0)$.
		Equations \eqref{eq:rank-one-node-projection} and \eqref{eq:rank-one-node-norm} give
		\begin{equation}\label{eq:polecoeff}
			\sum_{k\in I}m_{k\alpha}|a_k(Pq_0)|=R\sum_{k\in I}m_{k\alpha}|a_k(q_0)|.
		\end{equation}

		Let $\mathbb D\subset B$ be a local holomorphic disk such that $\mathbb D\cap D_\alpha=\{p_0\}$ and $z_\alpha|_{\mathbb D}$ is a holomorphic coordinate centered at $p_0$.
		Write $p_{z_\alpha}\in\mathbb D$ for the point with coordinate $z_\alpha$, and let $q_{z_\alpha}$ be a holomorphic section of $E|_{\mathbb D}$ with central value $q_0$.
		Since $a_k(q_{z_\alpha})=a_k(q_0)+O(|z_\alpha|)$, equations \eqref{fp} and \eqref{eq:transverse-node-orders} give
		$$
			\A(q_{z_\alpha})=2\pi\sum_{k\in I}m_{k\alpha}|a_k(q_0)|\log\frac1{|z_\alpha|}+\operatorname{FP}_{\mathrm{aug}}(q_0)+o(1).
		$$
		Applying the same expansion to $P_{p_{z_\alpha}}q_{z_\alpha}$ and using \eqref{eq:polecoeff}, the logarithmic terms cancel, yielding
		$$
			\A(P_{p_{z_\alpha}}q_{z_\alpha})-R\A(q_{z_\alpha})\longrightarrow\operatorname{FP}_{\mathrm{aug}}(Pq_0)-R\operatorname{FP}_{\mathrm{aug}}(q_0)>0.
		$$
		This contradicts the definition of $R$.
		Thus $R=1$, and Proposition \ref{disks} proves (i).
	\end{proof}

	Together with the previously proved implication (i) $\Rightarrow$ (ii) in \S\ref{subsec:collar}, this completes the proof of Theorem \ref{criterion}.

	\subsection{Proof of Theorem \ref{thm:wp}}\label{subsec:wp}
	\begin{proof}
		To apply Theorem \ref{criterion}, we extend the WP orthogonal splitting across the boundary.
		\stepcounter{stepseries}
		\begin{step}
			The interior splitting.
		\end{step}
		Pass to a finite \'etale cover $U\to N$.
		Since $N$ is complex and WP totally geodesic, the WP orthogonal projection is holomorphic.
		Dualizing gives a holomorphic splitting $s_{\mathrm{WP}}:\Omega_U^1\to E|_U$ with $\KS\circ s_{\mathrm{WP}}=\mathrm{Id}$.
		For the WP cotangent norm $\|\cdot\|_{\mathrm{WP}}$, orthogonality gives
		\begin{equation}\label{eq:wp-minimal}
			\|s_{\mathrm{WP}}\lambda\|_{\mathrm{WP}}=\min_{\KS(q)=\lambda}\|q\|_{\mathrm{WP}}.
		\end{equation}

		\begin{step}
			Extension across general boundary points.
		\end{step}
		Use the normal finite model $(Y,D_Y)$ and the big open subset $U_1$ from Steps \ref{step:normal-model}--\ref{step:extend} of the proof of (i)$\Rightarrow$(ii) of Theorem \ref{criterion}.
		Their construction and the injectivity of $dh_{\log}$ use only algebraicity and immersion of the interior map.

		Near $p_0\in D_Y\cap U_1$, let $z_\alpha=0$ define the boundary and choose the adapted frame $(\sigma_i,\tau_k)$ of \eqref{eq:frame}.
		We need two estimates.
		\begin{itemize}
			\item The WP plumbing estimates \cite[Theorem 6]{OW} (see also \cite[Theorem 2 \& \S7]{MZ}) give
			$$
				\|\sigma_i\|_{\mathrm{WP}}^2=O\!\left(\left(1+\log\frac1{|t_i|}\right)^3\right),\quad
				\|\tau_k\|_{\mathrm{WP}}^2=O(1).
			$$

			\item By \cite[proof of Proposition 2.4]{McM} and Lemma \ref{collar}, after shrinking the neighborhood $W$ of $p_0$, there is a constant $c_0>0$ such that
			\begin{equation}\label{eq:wp-coefficient-lower}
				c_0\left(\sum_i|a_i(q)|^2+\sum_k|b_k(q)|^2\right)\le\|q\|_{\mathrm{WP}}^2
			\end{equation}
			for every $p\in W\cap U$ and $q\in Q(C_p)$.
		\end{itemize}

		As in Step \ref{step:extend} of the proof of (i)$\Rightarrow$(ii) of Theorem \ref{criterion}, each local logarithmic coframe element $\lambda$ admits a holomorphic lift $q^\lambda$ with bounded adapted-frame coefficients.
		Since $t_i=u_i z_\alpha^{m_i}$, the plumbing estimates and \eqref{eq:wp-minimal} imply
		$$
			\|s_{\mathrm{WP}}\lambda\|_{\mathrm{WP}}^2\le\|q^\lambda\|_{\mathrm{WP}}^2\le C\left(1+\log\frac1{|z_\alpha|}\right)^3.
		$$
		By \eqref{eq:wp-coefficient-lower}, every coefficient of $s_{\mathrm{WP}}\lambda$ is $O((1+\log(1/|z_\alpha|))^{3/2})$, locally uniformly in the remaining parameters.
		The same Laurent-coefficient argument therefore extends $s_{\mathrm{WP}}$ to a logarithmic splitting on $U_1$.

		\begin{step}
			Apply the criterion.
		\end{step}
		The dualization, reflexive extension, and adjunction argument in Step \ref{step:resolution} of the proof of (i)$\Rightarrow$(ii) of Theorem \ref{criterion} extends this splitting to
		$$
			s_{\mathrm{WP}}:\Omega_B^1(\log D)\longrightarrow E,\quad \KS\circ s_{\mathrm{WP}}=\mathrm{Id}.
		$$
		Theorem \ref{criterion} now implies that $N$ is Teichm\"uller totally geodesic.
		Finiteness follows from Wright's theorem in dimension at least two \cite[Theorem 1.2]{Wright} and Hu--Zuo's theorem for WP totally geodesic curves \cite[Theorem A]{HZ}.
	\end{proof}

	\par\endgroup

\appendix
	\section{Proof of Lemma \ref{lem:propagation}}\label{app:propagation}
	In this appendix, we prove Lemma \ref{lem:propagation}. Assume throughout that $R>1$. We first show that $\|P_p\|_1<R$ on every smooth fiber. If the bounded block attains $R$ on a boundary stratum, we use the Teichm\"uller flow to find a further degeneration at which the new collar block $\Pnod$ attains $R$.

	\subsection{Excluding a maximum on a smooth fiber}

	Suppose to the contrary that $\|P_p\|_1=R$ at some $p\in U$.
	Choose $q\in Q(C_p)\setminus\{0\}$ with $\A(Pq)=R\A(q)$. Let $\mu_{Pq}:=[\overline{Pq}/|Pq|]\in H^1(C_p,T_{C_p}(-\Sigma_{C_p}))$. Set $v:=R^{-1}s^\vee\mu_{Pq}$ and identify $T_pU$ with its image under $d\iota$.
	Since $P^\vee=d\iota\circ s^\vee$, we have
	$$ \|v\|_{\mathrm{Teich}}\le1,\quad \frac{\langle v,q\rangle}{\A(q)}=\frac{\langle\mu_{Pq},Pq\rangle}{R\A(q)}=1. $$
	Hence $\mu_q=v\in T_pU$. Let $\psi:\mathbb D\to Q\mathcal T_{g,n}$ be the standard
holomorphic lift of the Teichm\"uller disk generated by $q$ defined in \eqref{eq:holoTeichflow}, with $\psi(0)=q$. Then $\psi'(0)\in T_{(p,q)}(E|_U)$ and we may find a local holomorphic curve $\gamma$ of $E|_U$ such that $\gamma(0)=q$ and $\gamma'(0)=\psi'(0)$. Thus $\mathcal L_{\gamma'(0)}\A=-\A(q).$ Proposition \ref{jet} gives
	$$ -\A(Pq)\mathcal K_{Pq}(\mu_q)\le \mathcal L_{\gamma'(0)}(\A\circ P)\le R \mathcal L_{\gamma'(0)}\A=-R\A(q)=-\A(Pq). $$
	Together with $\mathcal K_{Pq}(\mu_q)\le1$, this forces $\mathcal K_{Pq}(\mu_q)=1$. Then $Pq\in\C^\times q$ by \cite[\S2.2, p. 65, after (3)]{GH}.
	Since $P^2=P$ and $Pq\ne0$, we obtain $Pq=q$, contradicting $\A(Pq)=R\A(q)$.

	\subsection{The equality locus on a boundary stratum}
	For part (2) of Lemma \ref{lem:propagation}, we begin by choosing an extremal differential supported on a single component of the normalization.

	Let $S$ be a compact labeled closed boundary stratum, and suppose that $\|\Pbd\|_{\mathrm{bd}}=R$ at a point $p\in S^\circ$.
	Recall $\Qbd(C_{p})=\bigoplus_A Q_A$ and $\Abd$ defined at the beginning of Section \ref{subsec:collar}. Choose $\boldsymbol{\mathrm q}=(q_A)_A$ such that $\Abd(\boldsymbol{\mathrm q})=1$ and $\Abd(\Pbd\boldsymbol{\mathrm q})=R$.
	The triangle inequality gives
	$$ R=\Abd(\Pbd\boldsymbol{\mathrm q})\le\sum_A\Abd(\Pbd q_A)\le R\sum_A\A(q_A)=R. $$
	Thus $\Abd(\Pbd q_A)=R\A(q_A)$ for every $A$.
	Choose and fix $A$ with $q_A\ne0$ and set $q_0:=q_A$, regarded as $(q_0,0)\in Q_A\oplus\bigoplus_{m\ne A}Q_m=\Qbd(C_p)$.
	Then
	$$ \Abd(\Pbd q_0)=R\A(q_0). $$

	Although $q_0$ is supported on a single component, its image under $\Pbd$ may have several nonzero components. We keep track of their areas separately.

	Recall the map $j$ defined in \eqref{eq:boundary-family-map}, and let $j_A:S^\circ\to\M_{g_A,n_A}$ be its $A$th component.
	Set $\mathcal E_A:=j_A^*\Omega^1_{\M_{g_A,n_A}}$, viewed as a subbundle of $E_{\mathrm{bd},S}|_{S^\circ}$ by taking the rest parts to be zero.
	Regard $q_0$ as a point of $(\mathcal E_A)_p$, and let $q$ vary in a neighborhood of $q_0$ in $\mathcal E_A$.
	With respect to the decomposition $\Qbd=\oplus Q_m$, set
	$$ \psi_m(q):=(\Pbd q)_m. $$
	Let $\mathcal J:=\{m:\psi_m(q_0)\ne0\}$, and shrink the neighborhood $\Omega\subset \mathcal E_A$ of $q_0$ so that $q$ and every $\psi_m(q)$ with $m\in\mathcal J$ remain nonzero.
	Define
	$$ F(q):=\log\frac{\sum_{m\in\mathcal J}\A(\psi_m(q))}{R\A(q)}. $$
	The function $F$ is of class $C^1$ on $\Omega$, with $F\le0$ and $F(q_0)=0$. We write
	$$
		\mathscr F:=\{q\in\Omega:F(q)=0\}
	$$
	for the equality locus. At each point of $\mathscr F$, the components indexed by $\mathcal J$ already account for the full area $R\A(q)$.

	To estimate the Levi form of $F$ near $\mathscr F$, we first construct a lift of the minimizing jet. Choose a smooth splitting $\sigma$ of $\pi_{\mathrm{bd}}$ defined in \eqref{eq:target-quotient}, which exists by a partition of unity. We claim that
	\begin{align}\label{eq:Pbdvee}
		dj_{\log}\circ \bigl(\rho_S\circ s^\vee\circ\sigma\bigr)=\Pbd^\vee.
	\end{align}
	Using the upper triangular property \eqref{eq:divisor-blocks}, one can directly verify $\pi_{\mathrm{bd}}\circ P^\vee
	=\Pbd^\vee\circ\pi_{\mathrm{bd}}.$ Thus by \eqref{eq:quotient-compatibility}
	$$ dj_{\log}\circ \bigl(\rho_S\circ s^\vee\circ\sigma\bigr)=\pi_{\mathrm{bd}}\circ d\iota_{\log}\circ s^\vee\circ\sigma= \pi_{\mathrm{bd}}\circ P^\vee\circ\sigma=\Pbd^\vee, $$
	as desired.

	Apply $\bigl(\rho_S\circ s^\vee\circ\sigma\bigr)/R$ to the tuple $(\mu_{\psi_m(q)})_{m\in\mathcal J}$, extended by zero on the other components, and denote the resulting tangent by $v(q)$.
	Let $v_m(q):=((dj_{\log})v(q))_m$.
	Since the dual of the sum norm is the maximum norm and the tuple has norm one, \eqref{eq:Pbdvee} and duality give $\|v_m(q)\|_{\mathrm{Teich}}\le\|\Pbd\|_{\mathrm{bd}}/R\le1$. Then we have
	\begin{equation}\label{eq:expF}
		\frac{\langle v_A(q),q\rangle}{\A(q)}
		=\frac{\sum_{m\in\mathcal J}\langle\mu_{\psi_m(q)},\psi_m(q)\rangle}{R\A(q)}
		=e^{F(q)}.
	\end{equation}
	Since $\A$ is $C^1$ off the zero section, the tangents $\mu_{\psi_m(q)}$ depend continuously on $q$. Hence so do $v(q)$ and all $v_m(q)$.
	Fix $q\in\Omega$ lying over $p\in S^\circ$.
	By Proposition \ref{jet}, the input quadratic $q$ admits a unique minimizing jet above $v_A(q)$, denoted by
	$$ Z_{\min,A}(q)\in T_{(j_A(p),q)}Q\mathcal T_{g_A,n_A}. $$
	It satisfies
	$$ d\pi_{g_A,n_A}\bigl(Z_{\min,A}(q)\bigr)=v_A(q)=dj_A(v(q)). $$
	Since $\mathcal E_A$ is the pullback of the input quadratic bundle by $j_A$, Corollary \ref{cor:pullback-jet} gives a unique $Z(q)\in T_q\mathcal E_A$ projecting to $v(q)$ with input image $Z_{\min,A}(q)$.
	It is precisely the compatible pair
	$$ Z(q)=\bigl(v(q),Z_{\min,A}(q)\bigr). $$
	The minimizing identities \eqref{eq:chara_min_jet} therefore give
	$$ \partial_{Z(q)}\A=0,\quad \mathcal L_{Z(q)}\log\A=-\mathcal K_q(v_A(q)). $$

	All derivatives below are evaluated at $q$, and $Z$ denotes the chosen jet at $q$.
	Applying \eqref{variation} gives for any $m\in\mathcal J$,
	$$ \mathcal L_Z(\A\circ\psi_m)\ge-\A(\psi_m(q))\mathcal K_{\psi_m(q)}(v_m(q))
		+\frac{|\partial_Z(\A\circ\psi_m)|^2}{\A(\psi_m(q))}. $$
	Since $\partial_Z\A=0$, logarithmic differentiation gives
	\begin{align*}
		\partial_Z F
		&=\frac{\sum_{m\in\mathcal J}\partial_Z(\A\circ\psi_m)}
		       {\sum_{m\in\mathcal J}\A(\psi_m(q))},\\
		\mathcal L_Z F
		&=\mathcal K_q(v_A(q))+
		\frac{\mathcal L_Z\bigl(\sum_{m\in\mathcal J}\A\circ\psi_m\bigr)}
		     {\sum_{m\in\mathcal J}\A(\psi_m(q))}-|\partial_Z F|^2.
	\end{align*}

	To keep track of equality in the Cauchy--Schwarz inequality, we expand the squares and use the formula for $\partial_Z F$ to obtain
	\begin{align*}
		\sum_{m\in\mathcal J}\frac{|\partial_Z(\A\circ\psi_m)|^2}{\A(\psi_m(q))}
		   -|\partial_Z F|^2\sum_{m\in\mathcal J}\A(\psi_m(q))=\sum_{m\in\mathcal J}\A(\psi_m(q))
		\bigl|\partial_Z\log(\A\circ\psi_m)-\partial_Z F\bigr|^2.
	\end{align*}
	Using $\sum_{m\in\mathcal J}\A(\psi_m(q))=Re^{F(q)}\A(q)$, \eqref{eq:ineqK} and \eqref{eq:expF}, we obtain
	\begin{equation}\label{maximum}
		\begin{aligned}
		    \mathcal L_ZF
		    &\ge\mathcal K_q(v_A(q))-1\\
		    &\quad+\sum_{m\in\mathcal J}\frac{\A(\psi_m(q))}{R e^{F(q)}\A(q)}
		    \Bigl(1-\mathcal K_{\psi_m(q)}(v_m(q))
		    +\bigl|\partial_Z\log(\A\circ\psi_m)-\partial_Z F\bigr|^2\Bigr)\\
		    &\ge e^{2F(q)}-1\ge2F(q).
		\end{aligned}
	\end{equation}

	At a point $q\in\mathscr F$, norm duality gives $v_A(q)=\mu_q$, so $\mathcal K_q(v_A(q))=1$.
	Since $F$ attains its maximum at $q$, we have $\mathcal L_ZF\le0$ and $\partial_ZF=0$.
	Thus every nonnegative summand in \eqref{maximum} vanishes, giving
	\begin{equation}\label{contact} \mathcal K_{\psi_m(q)}(v_m(q))=1,\quad \partial_Z(\A\circ\psi_m)=0\quad(m\in\mathcal J). \end{equation}

	\subsection{From the equality locus to a new collar block}
	Let $Z(q)$ be the lifted minimizing jet constructed above, and put $Z_{\mathbb R}(q):=Z(q)+\overline{Z(q)}$.

	\stepcounter{stepseries}
	\Needspace{5\baselineskip}
	\begin{step}
		A local trajectory in the equality locus.
	\end{step}
	We aim to show that $Z_{\mathbb R}$ is tangent to $\mathscr F$.
	Since $\mathscr F$ need not be a manifold, we formulate this using real supporting functions, following \cite[\S3]{HN03}.
	For each fixed $x\in\mathscr F$, let $\rho\in C^2(V,\mathbb R)$, where $V\subset\Omega$ is a neighborhood of $x$, satisfy
	$$ \rho(x)=0,\quad \rho|_{\mathscr F\cap V}\le0. $$
	We shall prove
	\begin{equation}\label{eq:real-tangency} (Z_{\mathbb R}\rho)(x)=d\rho_x(Z_{\mathbb R}(x))=0 \end{equation}
	for every $x$ and every such $\rho$.

	Fix $x$ and $\rho$ as above, and suppose $(Z_{\mathbb R}\rho)(x)\ne0$.
	Choose local holomorphic coordinates with their standard Euclidean metric.
	For $\lambda>0$, define
	$$ \varphi(z):=\exp\bigl(\lambda(\rho(z)-|z-x|^2)\bigr)-1. $$
	Since $(Z_{\mathbb R}\rho)(x)=2\operatorname{Re}\partial_{Z(x)}\rho\ne0$, we have $\partial_{Z(x)}\rho\ne0$.
	A direct calculation at $x$ gives
	$$ \mathcal L_{Z(x)}\varphi
		=\lambda\bigl(\mathcal L_{Z(x)}\rho-|Z(x)|^2\bigr)
		+\lambda^2|\partial_{Z(x)}\rho|^2>0 $$
	for sufficiently large $\lambda$.
	As $q\to x$, we have $v(q)\to v(x)$ and $v_A(q)\to v_A(x)=\mu_x$, with $\|v_A(q)\|_{\mathrm{Teich}}\le1$.
	Corollary \ref{cor:pullback-jet} therefore gives $Z(q)\to Z(x)$.
	Since $\varphi(x)=0$, we may choose a small closed ball $\overline{B(x,r)}\Subset V$ such that
	\begin{equation}\label{eq:Lvarphi}
		\mathcal L_{Z(q)}\varphi>2\varphi(q)\quad(q\in\overline{B(x,r)}).
	\end{equation}

	On $\partial B(x,r)\cap\mathscr F$ we have $\rho\le0$, so $\varphi\le e^{-\lambda r^2}-1<0$.
	On the compact part of $\partial B(x,r)$ where $\varphi\ge0$, the function $F$ is therefore strictly negative.
	It follows that, for all sufficiently small $\epsilon>0$,
	$$ G_\epsilon:=F+\epsilon\varphi<0\quad\text{on }\partial B(x,r),\quad G_\epsilon(x)=0. $$
	Thus $G_\epsilon$ attains a nonnegative maximum at an interior point $q_\epsilon$.
	At this maximum, \eqref{maximum} and \eqref{eq:Lvarphi} give
	\begin{align*}
		0\ge\mathcal L_{Z(q_\epsilon)}G_\epsilon
		&\ge2F(q_\epsilon)+\epsilon\mathcal L_{Z(q_\epsilon)}\varphi
		>2G_\epsilon(q_\epsilon)\ge0,
	\end{align*}
	a contradiction.
	This proves \eqref{eq:real-tangency}.

	By Section \ref{subsec:jet}, $Z_{\mathbb R}|_{\mathscr F}$ is continuous. Locally, we intersect $\mathscr F$ with a small closed coordinate ball and extend the restricted vector field continuously, cutting it off near the boundary of the ball. 
Together with \eqref{eq:real-tangency}, the local form of the weak-invariance theorem \cite[Ch.4, \S2, Theorem 2.4]{CLSW} gives a $C^1$ trajectory through each $q_0\in\mathscr F$:
	$$ \gamma(0)=q_0,\quad \dot\gamma(t)=Z_{\mathbb R}(\gamma(t)),\quad \gamma(t)\in\mathscr F. $$
	The construction applies at every point of $\mathscr F$, so $\gamma$ can be continued past any finite endpoint provided that its image remains in a compact subset of $\Omega$.

	\begin{step}
	Identification of the projected trajectory with the Teichm\"uller orbit.
	\end{step}
	Write $p(t)$ for the projection of $\gamma(t)$ to $S^\circ$.
	Using markings along $p(t)$, let $\gamma_A(t)\in Q\mathcal T_{g_A,n_A}$ be the natural image of $\gamma(t)$.
	Since $\gamma\subset\mathscr F$, we have $v_A(q)=\mu_q$ along $\gamma$.
	The uniqueness assertion in Corollary \ref{cor:norming-jet} (a) therefore gives
	$$ \dot\gamma_A(t)=\left.\frac{d}{ds}\right|_{s=0}O_{\gamma_A(t)}(s). $$

	We prove that $\gamma_A(t)=O_{\gamma_A(0)}(t)$ for all sufficiently small $t>0$.
	Fix $\delta>0$ such that $\gamma$ is defined on $[0,\delta]$.
	The vector field
	$$ q\longmapsto\left.\frac{d}{ds}\right|_{s=0}O_q(s) $$
	is smooth in period coordinates on each stratum \cite[Corollary 2.3]{BCGGM}.
	Among the strata met by $\gamma_A|_{[0,\delta]}$, choose one $\mathcal S$ of maximal dimension.
	Then
	$$ \mathcal S\cap\overline{\mathcal S'}=\varnothing \quad\text{for every other stratum $\mathcal S'$ met by $\gamma_A|_{[0,\delta]}$}, $$
	so $\gamma_A^{-1}(\mathcal S)$ is relatively open in $[0,\delta]$.
	Fix $t_0$ in one of a connected component of $\gamma_A^{-1}(\mathcal S)$. The uniqueness of Teichm\"uller flow gives
	$$ \gamma_A(t)=O_{\gamma_A(t_0)}(t-t_0). $$
	At any endpoint $b\in[0,\delta]$, continuity gives $\gamma_A(b)=O_{\gamma_A(t_0)}(b-t_0)\in\mathcal S.$ Thus this component is also relatively closed and equals $[0,\delta]$.
	The flow property now gives the required identity.

Before proceeding further, we enlarge $\Omega$ to the full open locus
\[
\Omega:=\{q\in\mathcal E_A:q\ne0,\ 
\psi_m(q)\ne0\text{ for every }m\in\mathcal J\}.
\]
The preceding constructions
of $F$, $\mathscr F$ and $Z$ extend to this open set.
Since Steps (I) and (II) are local, they apply at every point
of $\mathscr F$ in the enlarged domain.

	\Needspace{5\baselineskip}
	\begin{step}
		Extension and a collar block of norm $R$.
	\end{step}
	Take a maximal forward continuation of $\gamma$ on $[0,t_{\mathrm{end}})$ and let $K$ be the closure of the path $p(t)$ in $S$.
	By Step (II), $\A(\gamma_A(t))=\A(q_0)>0$.
	Moreover, \eqref{contact} gives
	\[
		\frac{d}{dt}\A(\psi_m(\gamma(t)))
		=2\operatorname{Re}\partial_{Z(\gamma(t))}(\A\circ\psi_m)=0
		\quad(m\in\mathcal J).
	\]
	Hence
	\begin{equation}\label{eq:fixpsim}
		\A(\psi_m(\gamma(t)))=\A(\psi_m(q_0))>0
		\quad(m\in\mathcal J).
	\end{equation}

	Suppose that $K\subset S^\circ$.
	The sphere bundle $\{q\in\mathcal E_A|_K:\A(q)=\A(q_0)\}$ is then compact.
	By \eqref{eq:fixpsim}, the closure of
$\gamma([0,t_{\mathrm{end}}))$ in $\mathcal E_A$ is a compact subset of $\mathscr F$.
	If $t_{\mathrm{end}}<\infty$, continuity of $Z_{\mathbb R}|_{\mathscr F}$ gives a uniform bound on $\dot\gamma$, and hence $\gamma(t)$ converges to a point of $\mathscr F$ from which it can be continued.
	Maximality therefore forces $t_{\mathrm{end}}=\infty$.

	The Teichm\"uller disk generated by $q_0$ is not contained in any compact subset of $\M_{g_A,n_A}$ \cite[p. 2670]{LS}.
	This contradicts the compactness of $j_A(K)$.
	Thus $K\cap\partial S\ne\varnothing$, and we may choose $t_n\uparrow t_{\mathrm{end}}$ such that $p(t_n)\to p_\infty\in\partial S$.

	Since $\gamma(t_n)\in\mathscr F$, Proposition \ref{prop:limblock} gives $\|P_{\mathrm{bd}}(p(t_n))\|_{\mathrm{bd}}
= R$ because
    \[
\begin{aligned}
R\A(\gamma(t_n))
&=\sum_{m\in\mathcal J}\A(\psi_m(\gamma(t_n)))\le\sum_m\A(\psi_m(\gamma(t_n)))=\mathcal A_{\mathrm{bd}}
\bigl(P_{\mathrm{bd}}(p(t_n))\gamma(t_n)\bigr)\\
&\le\|P_{\mathrm{bd}}(p(t_n))\|_{\mathrm{bd}}
\A(\gamma(t_n))\le R\A(\gamma(t_n)).
\end{aligned}
\]
	
	Choosing $p_n\in U$ sufficiently close to $p(t_n)$, we may therefore arrange that
	$p_n\to p_\infty$ and $\|P_{p_n}\|_1>R-1/n$.
	Applying Proposition \ref{prop:limblock} at $p_\infty$ and passing to a subsequence, we obtain
	\[
		R=\lim_{n\to\infty}\|P_{p_n}\|_1=\limsup_{U\ni p\to p_\infty}\|P_p\|_1
		=\max\!\left\{\|\Pbd(p_\infty)\|_{\mathrm{bd}},
		                \|\Pnodlim\|_{\ell^1}\right\}.
	\]
	By the minimality of $\dim S$, we have $\|\Pbd(p_\infty)\|_{\mathrm{bd}}<R$.
	Hence $\|\Pnodlim\|_{\ell^1}=R$, completing the proof of Lemma \ref{lem:propagation}.

\bigskip\noindent\textbf{AI Declaration:} The authors formulated the research questions and contributed several ideas to this paper. In particular, inspired by the work of Hu--L\"u,--Zuo on the Arakelov equality \cite{HLZ}, they proposed using the second variation formula for the area functional stated in Lemma~\ref{lem:area-variation}. Building on these ideas, ChatGPT proposed the strategy for proving the contractivity of $P$ and completed the proofs of the norm propagation properties stated in Lemmata \ref{lem:propagation} and \ref{lem:reduction}. AI tools were also used for searching the literature and polishing the writing. All mathematical statements have been independently checked by both authors, who take full responsibility for the content.

    \end{document}